\documentclass[psamsfonts]{amsart}

\usepackage{amssymb,amsfonts}
\usepackage[all,arc]{xy}
\usepackage{enumerate}
\usepackage{etoolbox}
\usepackage{mathrsfs}
\usepackage{stmaryrd}
\usepackage{microtype}
\usepackage{hyperref}
\usepackage{cleveref}
\usepackage{comment}
\usepackage{xcolor}

\newtheorem{thm}{Theorem}[section]
\newtheorem{cor}[thm]{Corollary}
\newtheorem{prop}[thm]{Proposition}
\newtheorem{lem}[thm]{Lemma}

\theoremstyle{definition}
\newtheorem{defn}[thm]{Definition}

\newtheorem{remark}[thm]{Remark}

\theoremstyle{remark}

\newtheorem*{thmA*}{Theorem A}
\newtheorem*{thmB*}{Theorem B}
\newtheorem*{corC*}{Corollary C}

\DeclareMathOperator{\Trim}{\text{Trim}}
\DeclareMathOperator{\Pre}{\text{Pre}}
\DeclareMathOperator{\Post}{\text{Post}}
\DeclareMathOperator{\rt}{\text{rt}}

\newcommand{\R}{\mathbb{R}}
\newcommand{\Q}{\mathbb{Q}}
\newcommand{\T}{\mathbb{T}}
\newcommand{\Z}{\mathbb{Z}}
\renewcommand{\L}{\mathcal{L}}
\newcommand{\N}{\mathbb{N}}
\newcommand{\floor}[1]{\lfloor {#1} \rfloor}

\newcommand{\fpart}[1]{\llfloor {#1} \rrfloor}
\newcommand{\abs}[1]{\left| {#1} \right|}
\newcommand{\trimclo}{\Trim^{\infty}(W_{G})}

\makeatletter
\let\c@equation\c@thm
\makeatother
\numberwithin{equation}{section}

\Crefname{lem}{Lemma}{Lemmas}
\Crefname{thm}{Theorem}{Theorems}
\Crefname{cor}{Corollary}{Corollaries}
\Crefname{defn}{Definition}{Definitions}

\AtBeginEnvironment{lem}{\crefalias{thm}{lem}}
\AtBeginEnvironment{cor}{\crefalias{thm}{cor}}
\AtBeginEnvironment{prop}{\crefalias{thm}{prop}}
\AtBeginEnvironment{defn}{\crefalias{thm}{defn}}
\AtBeginEnvironment{rem}{\crefalias{thm}{rem}}
\AtBeginEnvironment{conj}{\crefalias{thm}{conj}}

\usepackage{tikz}
\usetikzlibrary{decorations.pathreplacing, arrows.meta}
\definecolor{Gorange}{RGB}{232,128,28}
\tikzset{
  inG/.style={circle, draw=Gorange!80!black, fill=Gorange!35, minimum size=6pt, inner sep=0pt},
  pt/.style={circle, draw, fill=white, minimum size=5.5pt, inner sep=0pt},
  cur/.style={circle, draw, fill=black, minimum size=5.5pt, inner sep=0pt},
  lab/.style={font=\small},
  tiny/.style={font=\scriptsize},
  stp/.style={-{Stealth[length=4pt]}, shorten >=2.5pt, shorten <=2.5pt},
  mbrc/.style={decorate, decoration={brace, amplitude=5pt, mirror}},
}

\newcommand{\tbox}[5]{\draw[fill=#1] (#2,#4-0.22) rectangle (#3,#4+0.22);
  \node[lab] at ({(#2+#3)/2},#4) {#5};}

\newcommand{\clbr}[4][]{\draw[line width=0.8pt, #1] ([xshift=3.5pt]#2,#4) -- (#2,#4) -- (#2,#3) -- ([xshift=3.5pt]#2,#3);}

\title{Trimming Return Words of Irrational Rotations}

\author{Jason Cheng}
\address{Department of Mathematics, University of California, Berkeley, CA 94720}
\email{jason\_cxy@berkeley.edu}

\author{William Nguyen}
\address{Department of Mathematics, University of California, Berkeley, CA 94720}
\email{wtnguyen@berkeley.edu}

\author{Tom Stoiber}
\address{Department of Mathematics, University of California, Berkeley, CA 94720}
\email{tstoiber@berkeley.edu}

\begin{document}
    \begin{abstract}
        Let $T$ be an irrational rotation of the circle. Partition the circle into finitely many intervals, and designate one of them, $G$, to be the return interval. For each point on the circle, record the intervals the point lands in as it travels on its $T$-orbit. This forms an infinite word, and words in between visits of $G$ are called return words, all belonging to a finite set $W_{G}$. We study an operation called \emph{trimming} on $W_{G}$ which enlarges the set by adding new words formed by deleting from one word a suffix or prefix that also lies in the set, along with an adjacent letter. Repeating this until nothing new is added, we get the trim closure. A recent result shows that when the empty word, $\varepsilon$, lies in the trim closure, this gives rise to a unique continuation principle for the associated quasiperiodic Schr\"odinger operator. Thus, we study the conditions under which this occurs. We give a new proof of the known fact that this holds when the endpoints of the partition lie on pairwise distinct $T$-orbits. Using this method, we also show that this holds when we only require the endpoints other than those of $G$ to lie on pairwise distinct $T$-orbits. Finally, we show that for each irrational rotation, there exists a partition of the circle into four intervals for which $\varepsilon$ is not in the trim closure, and for which there exists a potential such that unique continuation does not hold.
    \end{abstract}

    \maketitle

    \section{Introduction}\label{sec:introduction}

    Return words, introduced independently by Durand~\cite{Durand98} and by Holton and Zamboni~\cite{HoltonZamboni99}, are a classical object in combinatorics on words. For codings of irrational rotations, they have been studied in~\cite{Vuillon01, Vuillon07, MasakovaPelantova13}; see~\cite{Lothaire02, Fogg02} for background. In this paper, we study an operation on collections of return words, motivated by the spectral theory of quasiperiodic Schr\"odinger operators. 
\begin{defn}
Let $\mathcal A$ be a finite alphabet and $\T =\bigcup_{\ell \in \mathcal A} I_{\ell }$ a decomposition into disjoint half-open intervals. Let $\mathcal{L}: \T \to \mathcal A$ be the map which associates to each interval its respective letter. For a frequency $\alpha\in \R\setminus \Q$ and phase $x\in \T$, we can define a quasiperiodic infinite word $w\in \mathcal A^{\Z}$ whose $n$-th letter is $\mathcal{L}(x+n\alpha)$.
\end{defn}
Throughout, we set $\T=\R/\Z$ and consider only partitions into half-open intervals of the form $[a,b)$. Quasiperiodic words depend on the phase $x$, but only up to reordering of specific building blocks, each of which repeats infinitely often. Designate one letter $s\in \mathcal{A}$ as a start-stop symbol. Then any quasiperiodic word decomposes into the form
\[ \ldots s v_{-1} s v_0 s v_{1} s v_2 s \ldots \]
with possibly empty words $(v_n)_{n\in \Z}$ that do not contain the letter $s$, the so-called return words of $s$. For a quasiperiodic word all return words have uniformly bounded length and hence there are only finitely many distinct return words. Moreover, the set of return words is independent of the starting phase $x$.

As we will describe now in some generality, the return words of a quasiperiodic word for generic partitions satisfy an intriguing combinatorial property, which has implications for the spectral theory of quasiperiodic Schrödinger operators.

    Consider the following operation on finite collections of words over an alphabet $\mathcal{A}$. Let $W$ be a finite set of words. We say a word $r$ is a residual of $W$ if there exist two words $w, u \in W$ and a letter $\ell \in \mathcal{A}$ such that
    \[ w = u\ell r \quad \text{ or } \quad w = r\ell u\]
    Notice that if $w, u$ are words in $W$ such that
    \[ w = \ell u \quad \text{ or } \quad w = u \ell\]
    then the empty word (that is, the unique word of length $0$), denoted $\varepsilon$, is a residual of $W$. Define the trim closure of $W$, denoted $\Trim^{\infty}(W)$, to be the smallest set containing $W$ such that, if $r$ is a residual of $\Trim^{\infty}(W)$, then $r \in \Trim^{\infty}(W)$.

 The originally surprising observation is that for the return words of a quasiperiodic word the empty word is almost always an element of the trim closure. To state the results precisely, let the endpoints of our half-open interval partition be $0 = a_0 < a_1 < \cdots < a_n < 1$, and let the start-stop symbol correspond to the return interval $G := [a_0, a_1)$. The irrational rotation takes the form $T : x \mapsto x + \alpha \mod{1}$ in this parametrization of $\T$ as the interval $[0,1)$, and we denote by $W_G$ the set of all return words of $G$ in the associated quasiperiodic word. It turns out that whether or not $\varepsilon \in \trimclo$ depends on whether or not the endpoints of the intervals lie on the same $T$-orbit. Our first result says that if all endpoints lie on pairwise distinct $T$-orbits, then $\varepsilon \in \trimclo$. For fixed $\alpha$ this is the case for Lebesgue-almost all choices of endpoints for the intervals, hence this may be considered the generic case.
    
    \begin{thmA*}
        If the endpoints $a_0, \ldots, a_n$ lie on pairwise distinct $T$-orbits, then $\varepsilon \in \trimclo$.
    \end{thmA*}
    
    A proof of this was first given in~\cite[Section 4.5]{JLS26} using a combination of analytic and combinatorial arguments by studying how the return words change if one slightly perturbs the endpoints of the intervals, allowing induction over the size of the return interval. This proof strategy breaks down if some of the endpoints are on the same orbit, since some perturbations can then change the return words in ways that are not compatible with our trimming rules. Our first main result is to give here an entirely new proof of the same result in \Cref{sec:thmA} (see \Cref{thm:thmA}). The advantage of this new proof is that it is better suited to handle algebraic coincidences. We then extend this strategy to show that in fact algebraic coincidences relating the endpoints $a_0, a_1$ of the return interval with the interior endpoints $a_2, \ldots, a_n$ are harmless:

    \begin{thmB*}
        If the interior endpoints $a_2, \ldots, a_n$ lie on pairwise distinct $T$-orbits, then $\varepsilon \in \trimclo$.
    \end{thmB*}

    In other words, we show that the ``algebraic coincidence'' that occurs when an endpoint of $G$ lies on the same $T$-orbit as another endpoint does not hinder our ability to trim down to $\varepsilon$. This asymmetry may seem counterintuitive, but the heuristic reason is explained in the introduction to \Cref{sec:thmB}. We also give its proof in \Cref{sec:thmB} (see \Cref{thm:thmB}). Since partitions with only three endpoints have only one interior endpoint, this also gives us a nice corollary.

    \begin{corC*}
        If the circle is partitioned into three intervals, then for every irrational rotation, $\varepsilon \in \trimclo$. 
    \end{corC*}

    We give a proof of Corollary C in \Cref{sec:thmB} (see \Cref{cor:corC}).

    In \Cref{sec:construct_counter}, we show that this is the best general result one can hope for, as there are always counterexamples with four intervals:
    \begin{prop}
    \label{prop:counterexample}
    For any $\alpha \in \R\setminus \Q$, there exists a partition of the circle into four intervals such that $\varepsilon \notin \trimclo$.
    \end{prop}
    
    Our methods also give additional criteria for whether $\varepsilon \in \trimclo$, stated in \Cref{sec:addresults}. These additional results are as follows. First, if every algebraic coincidence is of the form $a_i = T^{\pm 1} a_j$ (that is, it occurs after one rotation), then $\varepsilon \in \trimclo$ (see \Cref{prop:shortcoincidence}). Contrastingly, we also show that if every algebraic coincidence is sufficiently long, that is, $a_i = T^{k}a_j$, $k\neq 0$, implies $\abs{k} > \tau_m$, where $\tau_m$ is the maximum possible return time, then we still have $\varepsilon \in \trimclo$ (see \Cref{prop:longcoincidence}).

    \subsection*{Idea of Proof}

    The main idea of our proof is to ``color'' the circle. For a point $x \in \T$, define the pre-trajectory and post-trajectory of $x$, denoted $\Pre(x)$ and $\Post(x)$, to be the letters read out between its last return to $G$ and $x$ and those read out between $x$ and its next return to $G$, respectively. In other words, these are the words such that for $x \notin G$, there exists an $x_0 \in G$ whose return word can be written as $\Pre(x) \cdot \L(x) \cdot \Post(x)$, where $\L(x)$ is the letter at $x$. It turns out that these functions $\Pre$ and $\Post$ partition the circle into finitely many pieces on which both functions are constant, and we call such a piece ``colored'' if the values of $\Pre$ and $\Post$ on the piece lie in $\trimclo$. As the pre- and post-trajectories of points in $G$ are just return words, we know that pieces intersecting $G$ are colored, so in particular, at least one piece is colored. Then, if two adjacent pieces share either their pre- or post-trajectories, and one of them is colored, using the decomposition $\Pre(x)\L(x)\Post(x)$, we can conclude they both must be colored. The only points that stop our ability to expand our colored set are those at which both the pre- and post-trajectories change, which we call \emph{breaks}. These breaks are intimately related to the algebraic coincidences of the endpoints, so under the conditions on the algebraic coincidences in our theorems, we show either that there are no breaks (Theorem A) or that these breaks do not hinder coloring (Theorem B). Thus, inductively, we can color the entire circle, which, in particular, tells us that
    \[ \varepsilon = \Post(T^{-1}a_0) \in \trimclo. \]

Let us now discuss applications and relations to known results in the spectral theory of one-dimensional Schrödinger operators. 

For $w$ an infinite word in the alphabet $\mathcal{A}$, let a potential $V:\mathcal A\to\R$ be a function which assigns a real number to each letter. One can then consider for energies $E\in\R$ the eigenvalue problem of the discrete Schrödinger equation
\begin{equation}\label{eq:app_equation}
(H_w(V)\psi)(n):= \psi(n+1)+\psi(n-1)+V(w_n)\psi(n)=E\psi(n),\qquad n\in \Z, \;\psi:\Z\to \R.
\end{equation}
If $w$ is a quasiperiodic word, then the left-hand side is an example of a quasiperiodic Schrödinger operator, but more general aperiodic words such as those resulting from substitution rules have also received a lot of study. The spectrum of such a Schrödinger operator $H_w(V)$ as an operator on $\ell^2(\Z)$ is the closure of the set of all $E$ for which there exists a non-trivial polynomially bounded solution $\psi$ (by Schnol's theorem \cite{DamanikFillman24}).

The spectral theory of quasiperiodic Schr\"odinger operators whose potentials take only finitely many values goes back to the Fibonacci model \cite{KKT83,OPRSS83}. Its Sturmian generalization is particularly well understood: for every irrational frequency, every phase, and every assignment of two distinct potential values, the spectrum is a Cantor set of zero Lebesgue measure and the spectral measures are
purely singular continuous \cite{BIST89,DKL00}. More recently, Band,
Beckus, and Loewy proved a Dry Ten Martini result showing that all spectral gaps allowed by gap labelling are open \cite{BBL24}. 

Beyond the Sturmian case, Damanik and Lenz established zero-measure Cantor spectrum for nonconstant binary potentials with any fixed irrational frequency and almost every interval length \cite{DL06}. Combinatorial properties of quasiperiodic words such as recurrence, low complexity or Boshernitzan's condition play an important role in those results. More generally, Adamczewski and Damanik characterized linearly recurrent binary rotation codings using a generalized continued fraction expansion and derived consequences for the associated Schr\"odinger operators \cite{AD02}. 

In our terminology, the cases discussed above correspond to quasiperiodic words with just two different letters. Much less appears to be known for three or more letters. One aspect relating to combinatorial properties is absence of eigenvalues: For arbitrary finite interval partitions, one can use a three-block Gordon argument to show absence of eigenvalues for almost every frequency and almost
every phase \cite{DP86,Kaminaga96} by showing that the potentials have arbitrarily long triple repetitions\footnote{Recently, Hetzel and Pavlov have more precisely characterized the binary rotation codings for which the three-block Gordon argument applies almost surely \cite{HP26}.}. In the sense of Kotani, quasiperiodic potentials with jump discontinuities count as non-deterministic \cite{Kotani89, DK05}, which rules out absolutely continuous spectrum. Together with absence of eigenvalues, this implies typically purely singular continuous spectrum. 

Our motivation for studying return words and trimming rules also originates from one-dimensional Schrödinger operators.
\begin{defn}\label{def:app_uc}
\begin{enumerate}
    \item[(i)] Let $\psi:\Z\to \R$ be an arbitrary sequence satisfying the difference equation \eqref{eq:app_equation}. We say that such a solution $\psi$ vanishes at the letter $s\in \mathcal A$ if $\psi(n)=0$ for every $n\in \Z$ with $w_n=s$.
    \item[(ii)] We say the word $w$ (for a given potential $V$) satisfies unique continuation at $s$ if for every $E\in\R$ the only solution of
    \eqref{eq:app_equation} that vanishes at $s$ is the zero solution.
\end{enumerate}
\end{defn}
By linearity, unique continuation is equivalent to saying that for every $E$ a solution $\psi$ is uniquely determined by its values at the positions occupied by $s$. This condition is non-trivial: Since we do not impose $\ell^2$- or polynomial growth conditions, the space of solutions for each $E$ is two-dimensional corresponding to the two-dimensional space of initial conditions, hence the values at the letter $s$ do not necessarily single out one particular solution. In our cases of interest, occurrences of $s$ can be very rare but have positive density, hence it is not immediately obvious if unique continuation in this sense holds. The trimming rules are motivated by the fact that they make the following statement true:

\begin{prop}\label{prop:uc_intro}
    Suppose $w$ is an infinite word such that the collection $W$ of return words of some letter $s$ is a finite collection of finite words. If $\varepsilon \in \mathrm{Trim}^\infty(W)$ then $w$ satisfies unique continuation
    at $s$ for every potential $V$.
\end{prop}
This trimming criterion is only sufficient but not necessary. However, we will also show that there are in fact quasiperiodic words for which unique continuation does not hold:
\begin{prop}
For any $\alpha \in \R\setminus \Q$ there exists a partition of the circle into four intervals such that $\varepsilon \notin \trimclo$ for $G$ the interval corresponding to some letter $s$ and such that there is moreover a potential $V$ and energy $E$ such that unique continuation does not hold at $s$.
\end{prop}
This can be considered to be a strengthening of \Cref{prop:counterexample} since in fact the exact same partitions will give counterexamples for both.

\begin{remark}
Unique continuation for quasiperiodic words does not have immediate consequences for the spectrum, but it does imply an analogous unique continuation principle for quasiperiodic monotone piecewise continuous potentials which share some of the same discontinuity points (as is implicit in \cite[Section 4.4]{JLS26}). This was the original main motivation for studying this problem, as it is used in \cite{JLS26} as a crucial tool to prove Anderson localization for monotone potentials for which no two discontinuity points are on the same orbit. Any extension of \Cref{thm:thmB} to a more relaxed condition on algebraic coincidences immediately implies that the exact same relaxation is also possible for said localization result.
\end{remark}

Besides the applications to monotone potentials, counterexamples to unique continuation are also interesting in their own right. The following trichotomy characterizes the spectral implications:
\begin{prop}
\label{prop:spectral_trichotomy}
Consider the infinite quasiperiodic words $w(x)$, $x\in \T$, associated to a finite
partition and let $G=[a_0,a_1)$ be the return interval. If unique
continuation fails for $w(x_0)$ with some phase $x_0$, energy $E$, and potential $V$,
then exactly one of the following is true:
\begin{enumerate}
\item[(i)] On $\Z_{>0}$ with Dirichlet boundary condition
at $0$, the Schrödinger equation has an exponentially decaying
eigenfunction with energy $E$ for every $x\in G$.
\item[(ii)] On $\Z_{<0}$ with Dirichlet boundary condition
at $0$, the Schrödinger equation has an exponentially decaying
eigenfunction with energy $E$ for every $x\in G$.
\item[(iii)] For every $x\in\T$, the Schrödinger equation has a non-trivial
subexponentially growing solution with energy $E$.
Moreover, $E$ is in the essential spectrum and the Lyapunov exponent for that
energy vanishes, $L(E)=0$.
\end{enumerate}
By subexponential growth we mean that for every $\epsilon>0$ there exists a constant $C_\epsilon$ such that $|\psi(n)|\leq C_\epsilon e^{\epsilon|n|}$ for every $n\in \Z$.
\end{prop}

Furthermore, we show that each of those three cases does in fact occur for some quasiperiodic word and potential. Most interesting are the cases (i) and (ii): As mentioned above, a Gordon lemma argument shows that for arithmetically almost every $\alpha$ the Schrödinger equation with piecewise constant sampling function has no pure point spectrum on the full line $\Z$ for almost every phase $x$. In contrast, half-line Schrödinger operators may well have additional eigenvalues. In particular, already for binary words, eigenvalues inside a bulk gap can sometimes be forced to occur due to topological reasons \cite{KP19, KS25}. In contrast, our counterexamples exhibit that it is possible to have a {\sl fixed} energy which is an eigenvalue for an entire interval (thus positive measure set) of phases.

\subsection*{Further Questions}

In this paper, we state many sufficient conditions for $\varepsilon \in \trimclo$, but we have yet to find a necessary condition, so a complete characterization of when precisely $\varepsilon \in \trimclo$ in terms of $\alpha$ and the interval endpoints is still open. Similarly, the question of a complete characterization of when unique continuation holds besides the combinatorial criterion (which is only a sufficient condition) is also open.

\subsection*{Organization}
This paper is organized as follows. In \Cref{sec:prelim}, we introduce words and trimming, as well as irrational rotations, return words, and some of their important properties. Then, in \Cref{sec:trajectories}, we introduce pre- and post-trajectories and describe how they partition the circle. Then, we prove Theorem A in \Cref{sec:thmA}, present counterexamples to the general case in \Cref{sec:counterexamples}, and prove Theorem B in \Cref{sec:thmB}. We then prove some additional results that follow from our methods in \Cref{sec:addresults}, and construct a counterexample given any $\alpha$ in \Cref{sec:construct_counter}. Finally, in \Cref{sec:app}, we discuss the applications to Schrödinger operators.

\section{Preliminaries}\label{sec:prelim}

In this section, we introduce words and trimming, followed by irrational rotations and their return words. 

\subsection{Words and trimming}\label{sec:words}
We follow the notation and terminology used in~\cite[Appendix~D]{DamanikFillman24}.

\begin{defn}\label{def:words}
    Let $\mathcal{A}$ be a nonempty finite set $\{\ell_1, \ldots, \ell_n\}$ which we call an \emph{alphabet}. A \emph{word} over $\mathcal{A}$ is a finite sequence $w = (w_1, w_2, \ldots, w_k)$ with $w_i \in \mathcal{A}$, which we shall denote $w_1w_2\ldots w_k$ for simplicity. If $w = w_1w_2 \ldots w_k$, its \emph{length}, denoted $\abs{w}$, is $k$. We denote the unique word with length $0$ as $\varepsilon$. If $u = u_1u_2\ldots u_{k_1}$ and $v = v_1v_2 \ldots v_{k_2}$, then $uv = u_1u_2\ldots u_{k_1} v_1 v_2 \ldots v_{k_2}$. Let $\mathcal{A}^{*}$ be the set of all words over $\mathcal{A}$.
\end{defn} 

Now, we will introduce an operation on finite sets of words.

\begin{defn}\label{def:trimming}
    Let $W \subset \mathcal{A}^{*}$ be a finite set of words. We say a word $r \in \mathcal{A}^{*}$ is a \emph{residual} of $W$ if there exist words $w, u \in W$ and a letter $\ell \in \mathcal{A}$ such that either
    \[ w = u\ell r \quad \text{ or } \quad w = r\ell u\]
    Then, define
    \[ \Trim(W) = W \cup \{r \in \mathcal{A}^{*} : r \text{ is a residual of } W\} \]
\end{defn}

Let $\mathcal{F}(W)$ be the set of factors of words in $W$. Now, letting $\Trim^{k}$ be the $k$-fold iterate of $\Trim$, notice that, since a residual of a set of words is a factor of one of its words, we have
\[ W \subseteq \Trim(W) \subseteq \Trim^2(W) \subseteq \cdots \subseteq \mathcal{F}(W). \]
If $W$ is finite, then $\mathcal{F}(W)$ is finite, so the sequence $\Trim^{k}(W)$ must eventually stabilize. Thus, the following definition is well defined.

\begin{defn}\label{def:trimclosure}
    Let $W \subset \mathcal{A}^{*}$ be a finite set of words. Then, let the \emph{trim closure} of $W$ be the set
    \[ \Trim^{\infty}(W) := \Trim^{N}(W)\]
    where $N \in \N$ is such that $\Trim^{N + 1}(W) = \Trim^{N}(W)$. Equivalently, $\Trim^{\infty}(W) \subset \mathcal{A}^{*}$ is the smallest set containing $W$ and all residuals of itself. 
\end{defn}

\subsection{Irrational rotations and return words}\label{sec:setting}

We now introduce the setting for the rest of this paper, the circle $\T$, and the properties of irrational rotations starting from points on the circle. We will also introduce the return interval and the return words that come from it.

Let $\T = \R /\Z \simeq [0, 1)$ with the circle metric $d_{\T}(x, y) = \min_{m \in \Z}\{\abs{x - y - m}\}$. For $x, y \in \T$, let $[x, y)$ denote the positively oriented arc from $x$ to $y$, and let its length $\abs{[x, y)}$ be the unique $\lambda \in [0, 1)$ for which $y = x + \lambda \mod{1}$. Then, let $\alpha \in \R \setminus \Q$ and consider the map $T : \T \to \T$ defined by $T(x) = x + \alpha \mod{1}$. Note that replacing $\alpha$ with its fractional part does not change $T$, so we can take $\alpha \in [0, 1) \setminus \Q$. Observe that for all $k \in \Z$, $T^{k}$ is a bijection, an isometry for $d_{\T}$, and preserves our definitions of lengths; that is, $\abs{T^{k}[x, y)} = \abs{[x, y)}$. 

Now, fix $0 \leq a_0 < a_1 < \cdots < a_n < 1$, let $I_{i} = [a_{i - 1}, a_{i})$ for $i = 1, 2, \ldots, n + 1$, where $a_{n + 1} = a_0$, and let $\mathcal{E} = \{a_0, \ldots, a_n\}$ be the set of endpoints. Without loss of generality, take $a_0 = 0$. Notice that $\T = \coprod_{i = 1}^{n + 1} I_{i}$.

Finally, let $\mathcal{A} = \{\ell_1, \ell_2, \ldots, \ell_{n + 1}\}$, and define the coding map $\L : \T \to \mathcal{A}$ by $\L(x) = \ell_i$ if, and only if, $x \in I_{i}$. Now, let $G := I_{1} = [a_0, a_1)$. 

\begin{defn}\label{def:returntimes}
    For a point $x \in \mathbb{T}$, define the \emph{forward return time} of $x$ to $G$ as
    \[ \tau^{+}(x) := \min\{t \geq 1 : T^{t}x \in G\}\]
    and the \emph{backward return time} of $x$ to $G$ as
    \[ \tau^{-}(x) := \min\{t \geq 1 : T^{-t}x \in G\}\]
\end{defn}

\begin{lem}\label{lem:bndreturntimes}
    The maps $\tau^{+}, \tau^{-} : \mathbb{T} \to \N$, where $\N$ denotes the set of nonnegative integers, are bounded. 
\end{lem}
\begin{proof}
    Writing $G = [0, a_1)$, consider $G' = [0, a_1/2)$. By \cite{Slater50}, we know that the gaps between the elements of $\{n \in \N : T^{n}(0) \in G'\}$ are bounded by some $C$.
    
    Now, let $x \in \T$. As $\{T^{n}(0)\}_{n = 1}^{\infty}$ is dense in $\T$, we can find a $k$ such that $T^{k}(0) \in (x - \frac{1}{2}a_1, x]$. Then, by the fact above, we see that $T^{m}(T^{k}(0)) = T^{m + k}(0) \in G'$ for some $1 \leq m \leq C$, so as 
    \[ T^{m}(x) \in [T^{k + m}(0), T^{k + m}(0) + \frac{1}{2}a_1] \subseteq G\]
    we see that $\tau^{+}(x) \leq m \leq C$, so $\tau^{+}$ is bounded by $C$. 

    Then, as $\tau^{-}$ is just the forward return time of $T^{-1}$, another irrational rotation, the same argument applies.

\end{proof}

\begin{defn}\label{def:returnword}
    For a point $x \in G$, the \emph{return word} of $x$ to $G$ is
    \[ w_{G}(x) := \L(Tx)\L(T^2x)\L(T^3x) \cdots \L(T^{\tau^{+}(x) - 1}x) \]
    Let $W_{G} := \{w_{G}(x) : x \in G\}$ be the set of return words of $G$. 
\end{defn}

Now, we will show that the points of $G$ whose orbits hit an endpoint $a_i$ before returning partition $G$ into intervals on which the function $w_{G}$ is constant. It can then be shown, as in \cite[Lemma~4.22]{JLS26}, that if $\abs{G} \leq \|\alpha\|$, where $\|\alpha\|$ denotes the distance from $\alpha$ to the nearest integer, then distinct intervals correspond to distinct return words. 

\begin{lem}\label{lem:partitionOfG}
    For all $0 \leq k \leq n$, define
    \[ x_{k} = T^{-j_k}(a_{k})\]
    where $j_{k}$ is the smallest positive integer such that $T^{-j_k}(a_{k}) \in G$. If we let $0 = s_0 < s_1 < s_2 < \cdots < s_m < a_1$ be the sorted elements of $\{0, x_0, \ldots, x_n\}$ with duplicates removed, then $w_{G}$ is constant on each $[s_{i - 1}, s_{i})$ for $i = 1, \ldots, m + 1$ where $s_{m + 1} = a_1$.
\end{lem}
\begin{proof}
    By way of contradiction, suppose that there exist two points $x < y \in [s_{i - 1}, s_{i})$ such that
    \[ w_{G}(x) \ne w_{G}(y) \]
    Then, this implies that there exists some minimal $j \geq 1$ such that
    \[ \L(T^{j}x) \ne \L(T^{j}y)\]
    Notice that $j$ must be less than or equal to $\min\{\tau^{+}(x), \tau^{+}(y)\}$. Since $\L$ is constant on the intervals $[a_{l - 1}, a_{l})$, this implies there exists an $a_{l}$ such that
    \[ a_{l} \in (T^{j}x, T^{j}y] \]
    which implies that
    \[ T^{-j}a_{l} = a_{l} - j\alpha \in (x, y] \subseteq G\]
    Now, if there exists a $1 \leq k < j$ such that $a_{l} - k\alpha \in G$, then we see that as
    \[ a_{l} - k\alpha \in T^{-k}(T^{j}x, T^{j}y] = (T^{j - k}x, T^{j - k}y]\]
    this implies that $(T^{j - k}x, T^{j - k}y] \cap G \ne \emptyset$. Then, as $\abs{(x, y]} < \abs{G}$, this means that either $T^{j - k}x \in G$ or $T^{j - k}y \in G$, which contradicts that $\min\{\tau^{+}(x), \tau^{+}(y)\} \geq j > j - k$. Thus, $j = j_{l}$, so $x_{l} \in (x, y]$, which contradicts that $s_{i - 1} \leq x < y < s_{i}$. 
\end{proof}

\begin{cor}\label{cor:trimclofinite}
    The set $W_{G}$ of return words is finite. Thus, $\trimclo$ is a well-defined set. 
\end{cor}
\begin{proof}
    By \Cref{lem:partitionOfG}, the endpoints $s_1, \ldots, s_m$ partition $G$ into at most $m + 1$ intervals on which $w_{G}$ is constant, so as the number of return words is at most $m + 1$, and $m + 1 \leq (n + 1) + 1 = n + 2$, we see that $\abs{W_{G}} \leq n + 2$, which is finite.
\end{proof}

\section{Pre- and Post-Trajectories}\label{sec:trajectories}
In this section, we introduce pre- and post-trajectories, the main tools we will use to determine when $\varepsilon \in \trimclo$, and show how these trajectories relate to the prefixes and suffixes of return words. We then show that they partition the circle into finitely many intervals and characterize the points at which they change.

\subsection{Definitions and basic properties}

\begin{defn}\label{def:preposttrajectory}
    Let $x \in \T$. Define the \emph{post-trajectory} and \emph{pre-trajectory}, denoted $\Post(x)$ and $\Pre(x)$, respectively, by
    \begin{align*}
        \Post(x) &= \L(Tx) \L(T^2x) \cdots \L(T^{\tau^{+}(x) - 1}x)\\
        \Pre(x) &= \L(T^{-\tau^{-}(x) + 1}x)\L(T^{-\tau^{-}(x) + 2}x) \cdots \L(T^{-1}x)
    \end{align*}
    where if $\tau^{+}(x) = 1$, then $\Post(x) = \varepsilon$, and if $\tau^{-}(x) = 1$, then $\Pre(x) = \varepsilon$. 
\end{defn}

Before proving properties of pre- and post-trajectories, we introduce the useful notion of the root of a point and its properties.  Intuitively, the root of a point $x \in \T$ is the point at which the orbit of $x$ last visited $G$ before reaching $x$.

\begin{defn}\label{def:root}
    For $x \in \T$, define the \emph{root} of $x$ to be 
    \[ \rt_{G}(x):= T^{-\tau^{-}(x)}(x) \in G.\]
\end{defn}
Note that this is well-defined as $\tau^{-}(x)$ is finite by \Cref{lem:bndreturntimes}. For $x\in G$, the root $\rt_{G}(x)$ is given by the \emph{previous} visit to $G$ on the same orbit. The following are some useful properties of the root.

\begin{lem}\label{lem:propofroot}
    Let $x \in \T$ and $x_0 = \rt_{G}(x)$. Then, the following hold.
    \begin{enumerate}[(i)]
        \item\label{it:tau-root} If $x \in G$, then $\tau^{-}(x) = \tau^{+}(x_0)$.
        \item\label{it:tau-decomp} If $x \notin G$, then $\tau^{+}(x_0) = \tau^{-}(x) + \tau^{+}(x)$.
    \end{enumerate}
\end{lem}
\begin{proof}
    To show $\eqref{it:tau-root}$, let $x \in G$. We see that
    \begin{align*}
        \tau^{+}(x_0) &= \min\{t \geq 1 : T^{t}(x_0) \in G\}\\
        &= \min\{t \geq 1 : T^{t - \tau^{-}(x)}(x) \in G\}
    \end{align*}
    Then, as $T^{-i}(x) \notin G$ for $1 \leq i < \tau^{-}(x)$ by definition, and $T^{0}(x) = x \in G$, we see 
    \[ \min\{t \geq 1 : T^{t - \tau^{-}(x)}(x) \in G\} = \tau^{-}(x)\]
    giving us the desired equality.

    Now, to show \eqref{it:tau-decomp}, let $x \notin G$. Since 
    \[ T^{i}(x_0) \notin G \text{ for } 1 \leq i \leq \tau^{-}(x)\]
    by the definition of $\tau^{-}(x)$ and since $x \notin G$, we can write
    \begin{align*}
        \tau^{+}(x_0) &= \min\{t \geq 1 : T^{t}x_0 \in G\}\\
        &= \min\{t \geq 1 : T^{t + \tau^{-}(x)}x_0 \in G\} + \tau^{-}(x)\\
        &= \min\{t \geq 1 : T^{t}x \in G\} + \tau^{-}(x)\\
        &= \tau^{+}(x) + \tau^{-}(x)
    \end{align*}
    which was to be shown.
\end{proof}

\begin{figure}[htbp]
\centering
\begin{tikzpicture}
  \node[inG] (p0) at (0,0) {};
  \node[pt]  (p1) at (1.5,0) {};
  \node      (p2) at (2.5,0) {$\cdots$};
  \node[pt]  (p3) at (3.5,0) {};
  \node[cur] (p4) at (4.6,0) {};
  \node[pt]  (p5) at (5.7,0) {};
  \node      (p6) at (6.7,0) {$\cdots$};
  \node[pt]  (p7) at (7.6,0) {};
  \node[inG] (p8) at (9.3,0) {};
  \foreach \a/\b in {p0/p1,p1/p2,p2/p3,p3/p4,p4/p5,p5/p6,p6/p7,p7/p8}
    \draw[stp] (\a) -- (\b);

  \node[lab, above=3pt] at (p0) {$x_0$};
  \foreach \p/\t in {p1/{Tx_0},p3/{T^{-1}x},p4/{x},p5/{Tx},p7/{T^{\tau^+(x)-1}x},p8/{T^{\tau^+(x)}x}}
    \node[lab, above=3pt] at (\p) {$\t$};
  \node[lab, below=3pt, text=Gorange!80!black] at (p0) {$\in G$};
  \node[lab, below=3pt, text=Gorange!80!black] at (p8) {$\in G$};

  \draw[mbrc] (1.35,-0.3) -- (3.65,-0.3) node[midway, below=5pt, lab] {$\Pre(x)$};
  \node[lab] at (4.6,-0.66) {$\L(x)$};
  \draw[mbrc] (5.55,-0.3) -- (7.75,-0.3) node[midway, below=5pt, lab] {$\Post(x)$};
  \draw[mbrc] (1.35,-1.1) -- (7.75,-1.1) node[midway, below=5pt, lab] {$w_G(x_0) = \Pre(x)\L(x)\Post(x)$};
\end{tikzpicture}
\caption{The orbit through a point $x \notin G$, from its last visit to $G$ before $x$, namely $x_0 = \rt_G(x)$, to its next one. Orange points lie in $G$, and the other points lie outside $G$. Reading off the letters in between gives $w_G(x_0) = \Pre(x)\L(x)\Post(x)$ (\Cref{lem:charoftraj}).}
\label{fig:prepost}
\end{figure}
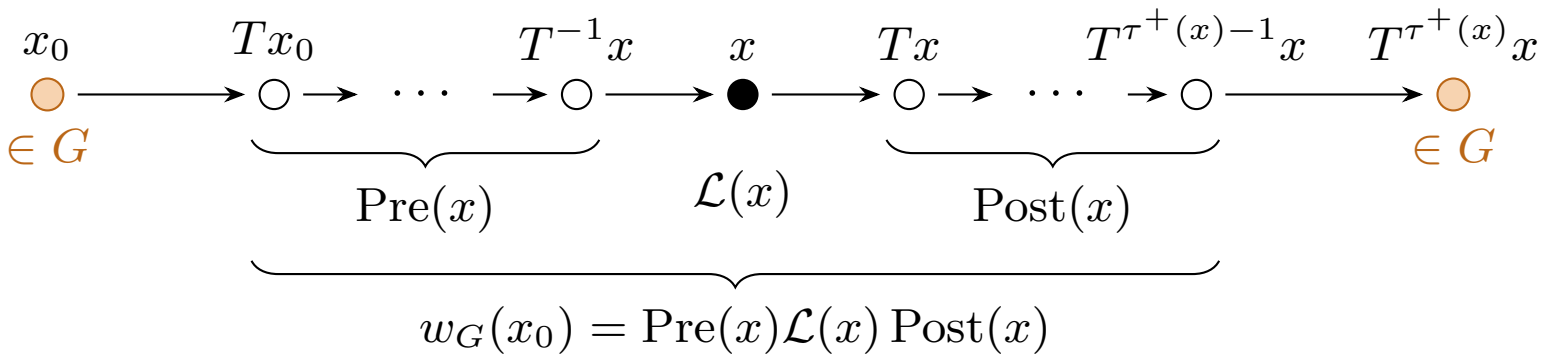

Now, we will prove one of the most useful lemmas in this paper. This lemma motivates the definition of the pre- and post-trajectory, as it states the intuitive notion that a point $x \notin G$ lies on the orbit of some point $x_0 \in G$, and reading out the return word of $x_0$ is equivalent to first reading out the pre-trajectory of $x$, then the letter at $x$, and finally the post-trajectory of $x$. This is depicted in \Cref{fig:prepost}.

\begin{lem}\label{lem:charoftraj}
    Let $x \in \T$ and $x_0 := \rt_{G}(x)$. If $x \in G$, then
    \begin{align}
        \Post(x) &= w_{G}(x) \label{eq:postinG}\\
        \Pre(x) &= w_{G}(x_0) \label{eq:preinG}
    \end{align}
    Otherwise, if $x \notin G$, then
    \[ w_{G}(x_0) = \Pre(x)\L(x)\Post(x) \]
    In particular, $\Pre(x)\L(x)\Post(x) \in W_{G}$ if $x\notin G$.
\end{lem}
\begin{proof}
    Suppose $x \in G$. As the definitions of $\Post(x)$ and $w_{G}(x)$ coincide in this case, $\eqref{eq:postinG}$ holds. Then, since $\tau^{+}(x_0) = \tau^{-}(x)$ by \Cref{lem:propofroot}, and
    \[ T^{-\tau^{-}(x)}(x) = x_0\]
    by definition, we see
    \begin{align*}
        \Pre(x) &= \L(T^{-\tau^{-}(x) + 1}x)\L(T^{-\tau^{-}(x) + 2}x)\cdots \L(T^{-1}x)\\
        &=\L(Tx_0)\L(T^{2}x_0)\cdots \L(T^{\tau^{+}(x_0) - 1}x_0)\\
        &= w_{G}(x_0)
    \end{align*}
    so \eqref{eq:preinG} also holds.

    Now, suppose $x \notin G$. Then, we have
    \[ \tau^{+}(x_0) = \tau^{-}(x) + \tau^{+}(x) \]
    by \Cref{lem:propofroot}. Thus, as we still have
    \[ T^{-\tau^{-}(x)}(x) = x_0\]
    we see
    \begin{align*}
        \Pre(x) &= \L(T^{-\tau^{-}(x) + 1}x)\L(T^{-\tau^{-}(x)+2}x) \cdots \L(T^{-1}x)\\
        &= \L(Tx_0)\L(T^{2}x_0)\cdots \L(T^{\tau^{-}(x) - 1}x_0)
    \end{align*}
    and
    \begin{align*}
        \Post(x) &= \L(Tx)\L(T^2x) \cdots \L(T^{\tau^{+}(x) - 1}x)\\
        &= \L(T^{\tau^{-}(x) + 1}x_0)\L(T^{\tau^{-}(x) + 2}x_0) \cdots \L(T^{\tau^{+}(x_0) - 1}x_0)
    \end{align*}    
    Therefore, as $T^{\tau^{-}(x)}(x_0) = x$,
    \begin{align*}
        w_{G}(x_0) &= \L(Tx_0)\cdots \L(T^{\tau^{-}(x)}x_0)\cdots\L(T^{\tau^{+}(x_0) - 1}x_0)\\
        &= \Pre(x)\L(x)\Post(x)
    \end{align*}
\end{proof}

\subsection{Geometry of pre- and post-trajectories}\label{sec:geometry}

We begin by proving the intuitive fact that points close to each other have similar pre- and post-trajectories.

\begin{lem}\label{lem:continuityoftraj}
    Let $z \in \T$. If $T^{i}(z) \notin \mathcal{E}$ for $i = 1, \ldots, \rho$ for some $\rho \geq 1$, then there exists a $\delta_1 > 0$ such that if $d_{\T}(x, z) < \delta_1$, then $\L(T^{i}(x)) = \L(T^{i}(z))$ for $i = 1, \ldots, \rho$.

    Similarly, if $T^{-j}(z) \notin \mathcal{E}$ for $j = 1, \ldots, \sigma$ for some $\sigma \geq 1$, then there exists a $\delta_2 > 0$ such that if $d_{\T}(x, z) < \delta_2$, then $\L(T^{-j}(x)) = \L(T^{-j}(z))$ for $j = 1, \ldots, \sigma$. 
\end{lem}
\begin{proof}
    Since $T^{i}(z) \notin \mathcal{E}$ for $i = 1, \ldots, \rho$, we may take
    \[ \delta_1 = \frac{1}{2} \cdot \min\{d_{\T}(T^{i}z, a_k): i = 1, \ldots, \rho, k = 0, \ldots, n\} > 0.\]
    Thus, for $x$ with $d_{\T}(x, z) < \delta_1$, since $d_{\T}(T^{i}x, T^{i}z) = d_{\T}(x, z) < \delta_1$, there cannot exist an $a_k$ that lies in the shorter arc between $T^{i}x$ and $T^{i}z$ for $i = 1, \ldots, \rho$, which implies that $\L(T^{i}x) = \L(T^{i}z)$ for $i = 1, \ldots, \rho$. 

    For the second statement of the lemma, take 
    \[ \delta_2 = \frac{1}{2} \cdot \min\{d_{\T}(T^{-j}z, a_k) : j = 1, \ldots, \sigma, k = 0, \ldots, n\} > 0 \]
    and the same argument as above follows.
\end{proof}

\begin{lem}\label{lem:postandprepartition}
    For all $x \in \T$, there exists a half-open interval of $\T$ containing $x$ on which $\Pre$ (resp. $\Post$) is constant. Additionally, these intervals have length at least $\min\{s_{i} - s_{i - 1} : i = 1, \ldots, m + 1\}$, where the $s_{i}$ are as defined in \Cref{lem:partitionOfG}. 
\end{lem}
\begin{proof}
    Let $x \in \T$, and let $x_0 = \rt_{G}(x)$. For brevity, let $\sigma = \tau^{-}(x)$. By \Cref{lem:partitionOfG}, there exists an interval $[s_{j - 1}, s_j)$ containing $x_0$ on which $w_{G}$ is constant. Consider $T^{\sigma}\left([s_{j - 1}, s_{j})\right)$. We see that it is a half-open interval, and that $x \in T^{\sigma}\left([s_{j - 1}, s_j)\right)$.

    Now, let $y \in T^{\sigma}\left([s_{j - 1}, s_{j})\right)$, and define
    \[ y_0 = T^{-\sigma}(y) \in [s_{j - 1}, s_{j}). \]
    We will show that $y_{0} = \rt_{G}(y)$. Since $w_{G}$ is constant on $[s_{j - 1}, s_j)$, the map $\L$ is constant on 
    \[ T^{k}\left([s_{j - 1}, s_{j})\right) \text{ for each }k = 1, \ldots, \tau^{+}(x_0). \]
    Now, as $\sigma \leq \tau^{+}(x_0)$ by \Cref{lem:propofroot}, and $T^{k}(x_0) \notin G$ for each $k = 1, \ldots, \sigma - 1$, we see that this also holds for $y_0$. Thus, $T^{-k}(y) \notin G$ for each $k = 1, \ldots, \sigma - 1$ and as $T^{-\sigma}(y) = y_0 \in G$, we see that $\tau^{-}(y) = \sigma$ and $y_0 = \rt_{G}(y)$. Also, as $x, y \in T^{\sigma}([s_{j - 1}, s_j))$, $\L(x) = \L(y)$, so $x \in G$ if, and only if, $y \in G$.  

    If $x \notin G$, then by \Cref{lem:charoftraj}
    \[ \Pre(x)\L(x)\Post(x) = w_{G}(x_0) = w_{G}(y_0) = \Pre(y)\L(y)\Post(y). \]
    Since
    \[ \abs{\Pre(x)} = \tau^{-}(x) - 1 = \sigma - 1  =\tau^{-}(y) - 1 = \abs{\Pre(y)},\]
    it follows that $\Pre(x) = \Pre(y)$ and $\Post(x) = \Post(y)$. Thus, take $T^{\sigma}([s_{j - 1}, s_j))$ to be the half-open interval on which both $\Post$ and $\Pre$ are constant. 

    Now, if $x \in G$, then by \Cref{lem:charoftraj}, 
    \[ \Pre(x) = w_{G}(x_0) = w_{G}(y_0) = \Pre(y)\]
    so we can take $T^{\sigma}([s_{j - 1}, s_j))$ to be the half-open interval on which $\Pre$ is constant. To find the half-open interval containing $x$ on which $\Post$ is constant, take the $[s_{k - 1}, s_{k}) \subseteq G$ containing $x$. By \Cref{lem:partitionOfG} and \Cref{lem:charoftraj}, $\Post$ is constant on this interval.

    Since all of these half-open intervals have length at least $\min\{s_{i} - s_{i - 1} : i = 1, \ldots, m + 1\}$, we have what was to be proven.  
\end{proof}
Note that although the proof of \Cref{lem:postandprepartition} does not construct the maximal such interval on which $\Pre$ (resp. $\Post$) is constant, we can always take the union of adjacent such intervals on which the value of $\Pre$ (resp. $\Post$) coincides, and since all these intervals have a lower-bounded length, we see that the resulting interval must also be half-open. 

\begin{defn}\label{def:jumps}
    Let $d \in \T$. We say $d$ is a \emph{$\Pre$-jump} if $\Pre$ is not constant on $(d - \eta, d]$ for any $\eta > 0$. Similarly, we say $d$ is a \emph{$\Post$-jump} if $\Post$ is not constant on $(d - \eta, d]$ for any $\eta > 0$. If $d$ is both a $\Pre$-jump and a $\Post$-jump, we call $d$ a \emph{break}.
\end{defn}
As $\Pre$ and $\Post$ are right-continuous by \Cref{lem:postandprepartition}, we see that the $\Pre$- and $\Post$-jumps of $\T$ are precisely the discontinuity points of $\Pre$ and $\Post$, respectively. There are only finitely many of them, since the lengths of the continuity intervals are bounded from below. Thus, let
\[ 0 \leq d_1 < \cdots < d_r < 1 \]
 be the $\Pre$- and $\Post$-jumps, and define $D_{i} := [d_{i}, d_{i + 1})$ where $d_{r + 1} := d_{1}$. Then, $\Pre$ and $\Post$ are constant on these intervals, so let $\Pre(D_{i})$ and $\Post(D_{i})$ denote these values.

The following lemma shows that the points at which pre/post-trajectories change lie on the $T$-orbits of the endpoints $a_0, \ldots, a_n$. This allows us to relate facts about the algebraic relationships between the endpoints $a_0, \ldots, a_n$ to facts about words on the circle. 

\begin{lem}\label{lem:charofjumps}
    If $d$ is a $\Pre$-jump, then $T^{-\sigma}d \in \mathcal{E}$ for some $1 \leq \sigma \leq \tau^{-}(d)$. Similarly, if $d$ is a $\Post$-jump, then $T^{\rho}d \in \mathcal{E}$ for some $1 \leq \rho \leq \tau^{+}(d)$. 
\end{lem}
\begin{proof}
    Suppose that $d$ is a $\Pre$-jump. By way of contradiction, suppose that $T^{-\sigma}d \notin \mathcal{E}$ for all $1 \leq \sigma \leq \tau^{-}(d)$. Then, by \Cref{lem:continuityoftraj}, there exists a $\delta > 0$ such that, if $d_{\T}(x, d) < \delta$, then
    \[ \L(T^{-j}(x)) = \L(T^{-j}(d)) \text{ for }1 \leq j \leq \tau^{-}(d)\]
    Now, as $T^{-\tau^{-}(d)}(d) \in G$, we have that $\tau^{-}(x) = \tau^{-}(d)$, which implies that
    \begin{align*}
        \Pre(x) &= \L(T^{-\tau^{-}(d) + 1}x)\L(T^{-\tau^{-}(d) + 2}x) \cdots \L(T^{-1}x)\\
        &= \L(T^{-\tau^{-}(d) + 1}d)\L(T^{-\tau^{-}(d) + 2}d) \cdots \L(T^{-1}d) = \Pre(d)
    \end{align*}
    However, this implies that $\Pre$ is constant on $(d - \delta, d]$, which contradicts that $d$ is a $\Pre$-jump.

    A similar argument proves the case when $d$ is a $\Post$-jump, using the forward-trajectory statement of \Cref{lem:continuityoftraj}.
\end{proof}

\section{Proof of Theorem A}\label{sec:thmA}

In this section, we will prove that in the generic case (that is, when the points of $\mathcal{E}$ lie on distinct $T$-orbits), the set of return words can be trimmed down to $\varepsilon$. We do this by ``coloring'' points whose pre- and post-trajectories are in $\trimclo$, and showing that this coloring spreads to the entire circle. 

\begin{defn}\label{def:colored}
    Let 
    \[ S := \{x \in \T : \Pre(x), \Post(x) \in \trimclo\}.\]
    We say that $x$ is \emph{colored} if $x \in S$.
\end{defn}

By \Cref{lem:charoftraj}, every point in $G$ is colored. The following lemma says that, to show that a point is colored, it suffices to show that one of its trajectories lies in $\trimclo$.

\begin{lem}\label{lem:suff_coloring}
    Let $x \in \T$. Then, the following are equivalent.
    \begin{enumerate}[(i)]
        \item $\Pre(x) \in \trimclo$.
        \item $\Post(x) \in \trimclo$.
        \item $x \in S$.
    \end{enumerate}
    In particular, as $\Pre$ and $\Post$ are constant on each $D_i$, we have
    \[ \Pre(D_i) \in \trimclo \iff \Post(D_i) \in \trimclo \iff D_i \subseteq S.\]
\end{lem}
\begin{proof}
    Since (iii) implies (i) and (ii) by the definition of $S$, it suffices to show that (i) $\implies$ (iii) and (ii) $\implies$ (iii).

    First, if $x \in G$, then by \Cref{lem:charoftraj}, $\Pre(x) \in W_{G}$ and $\Post(x) \in W_{G}$, so all conditions hold immediately. Thus, suppose $x \notin G$. Then, by \Cref{lem:charoftraj}, we have that
    \[ \Pre(x)\L(x)\Post(x) \in W_{G} \]
    Thus, by trimming, we see that
    \[ \Pre(x) \in \trimclo \iff \Post(x) \in \trimclo\]
    so if either holds, $x \in S$. 
\end{proof}

Now, we prove a quick lemma that allows us to show the inductive step.

\begin{lem}\label{lem:genericnoncoincide}
    If $a_s \ne T^{k}a_{t}$ for all $s, t$ and $k \ne 0$, then $\T$ has no breaks.
\end{lem}
\begin{proof}
    Suppose that $d$ is a break. Then, by \Cref{lem:charofjumps}, there exist $\sigma, \rho \geq 1$ and $a_{s}, a_{t} \in \mathcal{E}$ such that
    \[ T^{-\sigma}d = a_s \text{ and } T^{\rho}d = a_{t}. \]
    Thus, 
    \[ T^{\sigma}a_s = d = T^{-\rho}a_{t} \]
    so $a_{t} = T^{\rho + \sigma}a_{s}$. Since $\rho + \sigma \ne 0$, this contradicts our assumption. 
\end{proof}

\begin{lem}\label{lem:geomtrim}
    Let $D_{i} = [d_i, d_{i + 1})$ and $D_{i + 1} = [d_{i + 1}, d_{i + 2})$ be adjacent intervals as defined after \Cref{def:jumps}, and suppose that $d_{i + 1}$ is not a break. Then, 
    \[ D_i \subseteq S \iff D_{i + 1} \subseteq S.\]
\end{lem}
\begin{proof}
    $(\Rightarrow)$ Suppose $D_i \subseteq S$, so $\Pre(D_i), \Post(D_i) \in \trimclo$. First, if $D_{i + 1} \cap G \ne \emptyset$, then $D_{i + 1} \subseteq S$ by \Cref{lem:charoftraj}, as $\Pre(D_{i + 1})$ and $\Post(D_{i + 1})$ are return words. Thus, assume that $D_{i + 1} \cap G = \emptyset$. Now, since $d_{i + 1}$ is not a break, it is either not a $\Post$-jump or not a $\Pre$-jump. 

    If $d_{i + 1}$ is not a $\Post$-jump, this implies that $\Post(D_{i + 1}) = \Post(D_{i}) \in \trimclo$, so by \Cref{lem:suff_coloring}, $D_{i + 1} \subseteq S$. Similarly, if $d_{i + 1}$ is not a $\Pre$-jump, this implies that $\Pre(D_{i + 1}) = \Pre(D_{i}) \in \trimclo$, so by \Cref{lem:suff_coloring}, $D_{i + 1} \subseteq S$. Thus, in either case, $D_{i + 1} \subseteq S$.

    $(\Leftarrow)$ The argument is identical, swapping the roles of $D_{i + 1}$ and $D_{i}$.
\end{proof}

Now, we present a proof of Theorem A, as mentioned in the introduction. Note that, although stated differently, the condition that $a_s \ne T^{k}a_t$ for any $a_s, a_t \in \mathcal{E}$ and $k \ne 0$ is equivalent to the condition that the endpoints lie on pairwise distinct $T$-orbits.

\begin{thm}[Theorem~A]\label{thm:thmA}
    If $a_s \ne T^{k}a_t$ for all $a_s, a_t \in \mathcal{E}$ and $k \ne 0$, then $\varepsilon \in \trimclo$. 
\end{thm}
\begin{proof}
    We will show that for all intervals $D_{i}$, $D_i \subseteq S$. Then, as one of these intervals must contain $T^{-1}a_0$, and $\Post(T^{-1}a_0) = \varepsilon$, we must have that $\varepsilon \in \trimclo$. 

    First, since the intervals $D_{i}$ partition the circle, at least one of these intervals, $D_{j}$, must intersect $G$. Then, by \Cref{lem:charoftraj}, this implies $D_j \subseteq S$. Since no $d_{i}$ is a break by \Cref{lem:genericnoncoincide}, we see by \Cref{lem:geomtrim} that $D_{j + 1} \subseteq S$. Thus, by induction, $D_{i} \subseteq S$ for all $i$, which was to be shown.
\end{proof}

\section{Counterexamples to the General Case}\label{sec:counterexamples}

A natural question to ask is whether the condition that $a_{s} \ne T^{k}a_{t}$ for all $a_{s}, a_{t} \in \mathcal{E}$, $k \ne 0$ is needed, or whether it is just a technical condition for the proof. The following counterexample shows that it cannot simply be dropped.

Let $\alpha = \sqrt{3}$, and let 
\[ \{a_0, a_1, a_2, a_3\} = \{0, \fpart{3\sqrt{3}}, \fpart{5\sqrt{3}}, \fpart{\sqrt{3}}\}\]
where $\fpart{x} = x - \floor{x}$ is the fractional part of $x$. With this configuration, and assigning $G = [0, \fpart{3\sqrt{3}})$ and the letters $\mathtt{a, b, c}$ to the intervals $[\fpart{3\sqrt{3}}, \fpart{5\sqrt{3}})$, $[\fpart{5\sqrt{3}}, \fpart{\sqrt{3}})$, and $[\fpart{\sqrt{3}}, 1)$, respectively, we see that $W_{G} = \{\mathtt{caacba}, \mathtt{caa}\}$. It can be seen via a quick computation that
\[ \trimclo = \{\mathtt{caacba, caa, ba}\}\]
which does not contain $\varepsilon$. Note that this is not a counterexample to \Cref{thm:thmA} because $T^4(\fpart{\sqrt{3}}) = \fpart{5\sqrt{3}}$.

It also turns out that the condition in \Cref{thm:thmA} is not necessary. Let $\alpha = \sqrt{3}$ and
\[ \{a_0, a_1, a_2\} = \{0, \fpart{3\sqrt{3}}, \fpart{5\sqrt{3}}\}.\]
Assigning letters $\mathtt{a, b}$ to the first and second non-return intervals, respectively, we get $W_{G} = \{\mathtt{baabba, baa}\}$. We then see that
\[ \Trim^{1}(W_{G}) = \{\mathtt{baabba, baa, ba}\}\]
and as $\mathtt{baa} = \mathtt{ba} \cdot \mathtt{a} \cdot \varepsilon$, we see that $\varepsilon \in \Trim^{2}(W_{G}) \subseteq \trimclo$ despite still having that $T^2(\fpart{3\sqrt{3}}) = \fpart{5\sqrt{3}}$. Thus, there is a bit more nuance to when $\varepsilon \in \trimclo$, which is what we will explore in the next two sections. 

\section{Proof of Theorem B}\label{sec:thmB}

\begin{figure}[htbp]
\centering
\begin{tikzpicture}

  \begin{scope}[xshift=0cm]
    \node[lab, anchor=west] at (-0.1,0.75) {time $0$};
    \draw[line width=4pt, gray!12] (0,0) -- (2.6,0);
    \draw[line width=4pt, Gorange!40] (2.6,0) -- (4.4,0);
    \clbr{2.6}{-0.2}{0.2}
    \node[tiny] at (1.2,0.32) {$[d_{L-1}, d_L)$};
    \node[tiny, text=Gorange!80!black] at (3.5,0.32) {$G$};
    \node[pt] at (2.32,0) {};
    \node[cur] at (2.6,0) {};
    \node[lab, anchor=north east] at (2.42,-0.2) {$x$};
    \node[lab, anchor=north west] at (2.5,-0.2) {$d_L = a_0$};
  \end{scope}
  \draw[-{Stealth[length=5pt]}, thick] (4.8,0) -- (6.0,0) node[midway, above, lab] {$T^{\rho}$};

  \begin{scope}[xshift=6.4cm]
    \node[lab, anchor=west] at (-0.1,0.75) {time $\rho$};
    \draw[line width=4pt, Gorange!40] (0,0) -- (2.6,0);
    \draw[line width=4pt, gray!25] (2.6,0) -- (4.4,0);
    \clbr{2.6}{-0.2}{0.2}
    \node[tiny, text=Gorange!80!black] at (1.2,0.32) {$G$};
    \node[tiny] at (3.5,0.32) {$\L(a_1)$};
    \node[pt] at (2.32,0) {};
    \node[cur] at (2.6,0) {};
    \node[lab, anchor=north east] at (2.42,-0.2) {$T^{\rho}x$};
    \node[lab, anchor=north west] at (2.5,-0.2) {$a_1 = T^{\rho}d_L$};
  \end{scope}
 
  \begin{scope}[yshift=-1.9cm]
    \draw[dashed, gray] (3.3,0.35) -- (3.3,-1.15) node[below, tiny, text=black] {time $0$};
    \draw[dashed, gray] (6.35,0.35) -- (6.35,-1.15) node[below, tiny, text=black] {time $\rho$};
    \node[lab, anchor=east] at (0.05,0) {$d_L$:};
    \tbox{Gorange!35}{2.85}{3.75}{0}{$G$}
    \tbox{white}{3.75}{5.85}{0}{$\Post(x)$}
    \tbox{white}{5.85}{6.85}{0}{$\L(a_1)$}
    \tbox{white}{6.85}{8.75}{0}{$\Post(a_1)$}
    \tbox{Gorange!35}{8.75}{9.3}{0}{$G$}
    \node[lab, anchor=east] at (0.05,-0.8) {$x$:};
    \tbox{Gorange!35}{1.25}{1.8}{-0.8}{$G$}
    \tbox{white}{1.8}{2.85}{-0.8}{$\Pre(x)$}
    \tbox{white}{2.85}{3.75}{-0.8}{$\L(x)$}
    \tbox{white}{3.75}{5.85}{-0.8}{$\Post(x)$}
    \tbox{Gorange!35}{5.85}{6.85}{-0.8}{$G$}
  \end{scope}
\end{tikzpicture}
\caption{Case~1, when $T^{\rho}d_L = a_1$, in the proof of \Cref{lem:colorpossible}. Top: the circle near $d_L = a_0$ at time $0$, where $x$ is a nearby point to the left of $G$, and near $a_1$ at time $\rho$, where $x$ returns first and $d_{L}$ continues, following the orbit of $a_1$. Below: the return words through $d_L$ and $x$, aligned in time, which give $\Post(d_L) = \Post(x)\L(a_1)\Post(a_1)$.}
\label{fig:colorpossible}
\end{figure}
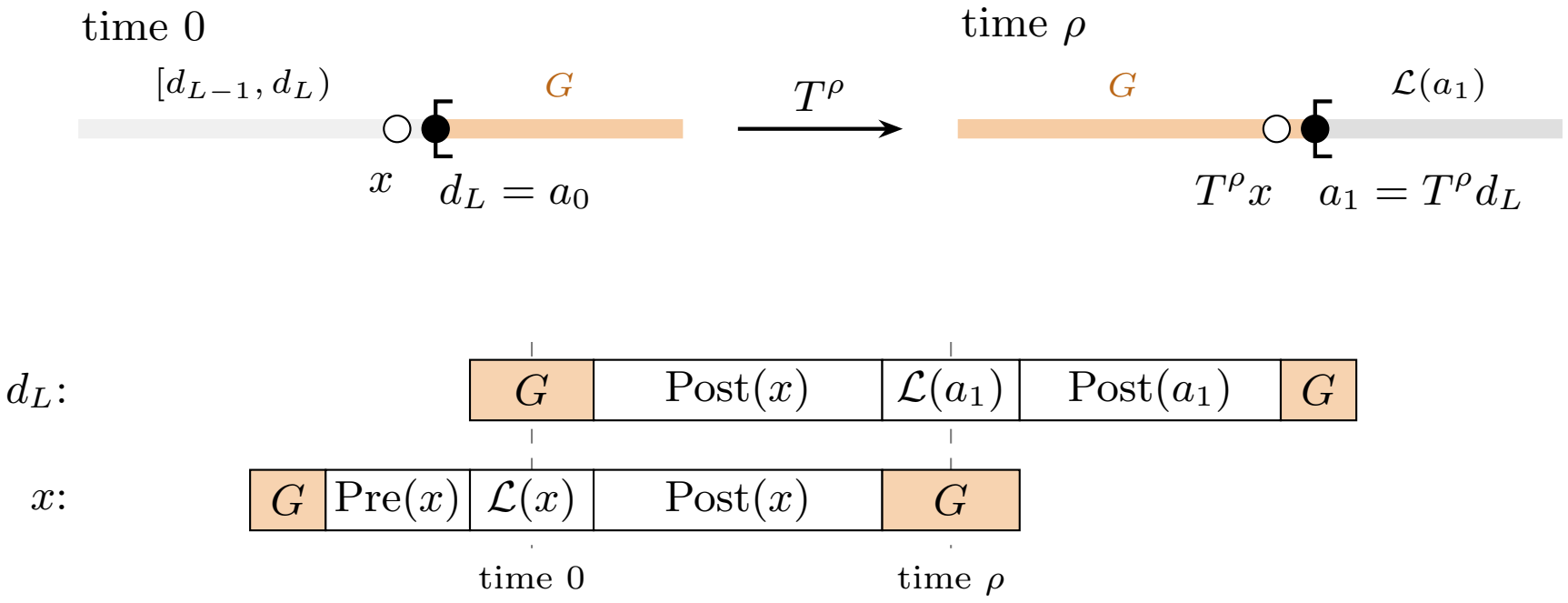

\begin{figure}[htbp]
\centering
\begin{tikzpicture}

  \node[lab, anchor=west] at (-0.1,0.75) {time $0$};
  \draw[line width=4pt, Gorange!18] (0,0) -- (2.6,0);
  \draw[line width=4pt, gray!12] (2.6,0) -- (4.4,0);
  \clbr{2.6}{-0.2}{0.2}
  \node[tiny] at (1.2,0.32) {$D_i \subseteq S$};
  \node[tiny] at (3.5,0.32) {$D_{i+1}$};
  \node[pt] at (2.32,0) {};
  \node[cur] at (2.6,0) {};
  \node[lab, anchor=north east] at (2.42,-0.2) {$x$};
  \node[lab, anchor=north west] at (2.5,-0.2) {$d = d_{i+1}$};
  \draw[-{Stealth[length=5pt]}, thick] (4.8,0) -- (6.0,0) node[midway, above, lab] {$T^{\rho}$};

  \begin{scope}[xshift=6.4cm]
    \node[lab, anchor=west] at (-0.1,0.75) {time $\rho$};
    \draw[line width=4pt, Gorange!40] (0,0) -- (2.6,0);
    \draw[line width=4pt, gray!25] (2.6,0) -- (4.4,0);
    \clbr{2.6}{-0.2}{0.2}
    \node[tiny, text=Gorange!80!black] at (1.2,0.32) {$G$};
    \node[tiny] at (3.5,0.32) {$\L(a_1)$};
    \node[pt] at (2.32,0) {};
    \node[cur] at (2.6,0) {};
    \node[lab, anchor=north east] at (2.42,-0.2) {$T^{\rho}x$};
    \node[lab, anchor=north west] at (2.5,-0.2) {$a_1 = T^{\rho}d$};
  \end{scope}

  \begin{scope}[yshift=-1.9cm]
    \draw[dashed, gray] (3.3,0.35) -- (3.3,-1.15) node[below, tiny, text=black] {time $0$};
    \draw[dashed, gray] (6.35,0.35) -- (6.35,-1.15) node[below, tiny, text=black] {time $\rho$};
    \node[lab, anchor=east] at (0.05,0) {$d$:};
    \tbox{Gorange!35}{0.2}{0.75}{0}{$G$}
    \tbox{white}{0.75}{2.85}{0}{$\Pre(d)$}
    \tbox{white}{2.85}{3.75}{0}{$\L(d)$}
    \tbox{white}{3.75}{5.85}{0}{$\Post(x)$}
    \tbox{white}{5.85}{6.85}{0}{$\L(a_1)$}
    \tbox{white}{6.85}{8.75}{0}{$\Post(a_1)$}
    \tbox{Gorange!35}{8.75}{9.3}{0}{$G$}
    \node[lab, anchor=east] at (0.05,-0.8) {$x$:};
    \tbox{Gorange!35}{1.25}{1.8}{-0.8}{$G$}
    \tbox{white}{1.8}{2.85}{-0.8}{$\Pre(x)$}
    \tbox{white}{2.85}{3.75}{-0.8}{$\L(x)$}
    \tbox{white}{3.75}{5.85}{-0.8}{$\Post(x)$}
    \tbox{Gorange!35}{5.85}{6.85}{-0.8}{$G$}
  \end{scope}
\end{tikzpicture}
\caption{Case~2 in the proof of \Cref{lem:geomtrim2}. Top: the circle near $d = d_{i+1}$ at time $0$, where $x \in D_i$ is a nearby point, and near $a_1$ at time $\rho$, where $x$ returns first and $d$ continues, following the orbit of $a_1$. Below: the return words through $d$ and $x$, aligned in time, which give $\Post(d) = \Post(x)\L(a_1)\Post(a_1)$.}
\label{fig:geomtrim2}
\end{figure}
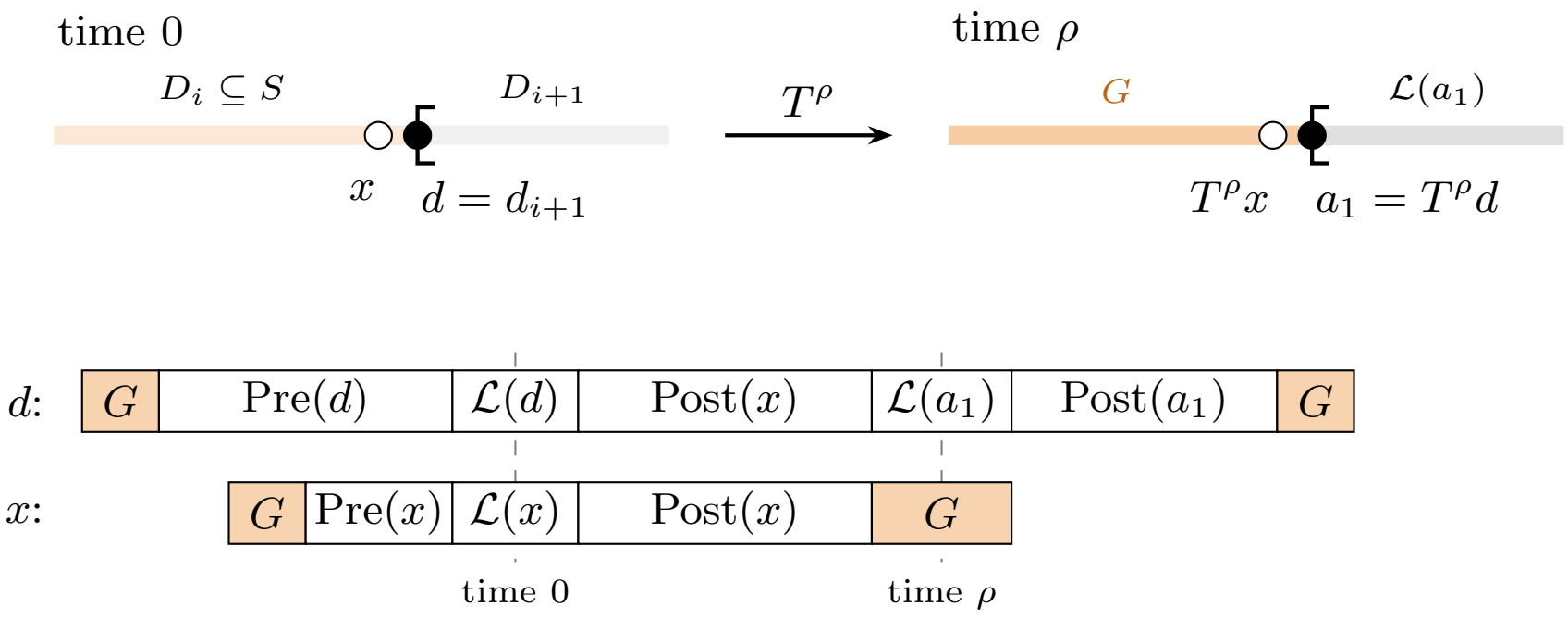

In this section, we will prove that, if we allow algebraic coincidences (that is, endpoints being on the same $T$-orbit as other endpoints), but only those that involve the endpoints of $G$ (namely, $a_0, a_1$), then we can still show $\varepsilon \in \trimclo$. It may seem counterintuitive that this is a special case, but the heuristic idea is that two trajectories that eventually straddle $a_0$ or $a_1$ do not correspond to words in which a letter differs, but instead correspond to one return word being a suffix/prefix of the other, something we can deal with using trimming. This idea is visualized in \Cref{fig:colorpossible} and \Cref{fig:geomtrim2}. The overall idea for the proof of Theorem B is identical to that of Theorem A; we only need to show additionally that breaks do not hinder our ability to color adjacent intervals in the inductive step.

First, we show that breaks, the objects that could possibly stop coloring, must lie on the same $T$-orbit as an endpoint of $G$.

\begin{lem}\label{lem:endpointrestriction}
    Suppose that for all $s, t$ and $k \ne 0$, $a_{s} = T^{k}a_t$ implies $s \in \{0, 1\}$ or $t \in \{0, 1\}$. Let $d \in \T$ and $\sigma, \rho \geq 1$ be such that $T^{-\sigma}d \in \mathcal{E}$ and $T^{\rho}d \in \mathcal{E}$. Then, either $T^{-\sigma}d$ or $T^{\rho}d$ is an endpoint of $G$. 
\end{lem}
\begin{proof}
    Let $T^{-\sigma}d = a_{s}$ and $T^{\rho}d = a_{t}$. Then, 
    \[ T^{-\rho}a_{t} = d = T^{\sigma}a_{s} \]
    so $T^{\rho + \sigma}a_{s} = a_{t}$. As $\rho + \sigma \ne 0$, we see that, by assumption,
    \[ \{T^{-\sigma}d, T^{\rho}d\} \cap \{a_{0}, a_{1}\} = \{a_{s}, a_{t}\} \cap \{a_{0}, a_{1}\} \ne \emptyset \]
    so either $T^{-\sigma}d$ or $T^{\rho}d$ is an endpoint of $G$. 
\end{proof}

Now, we will show that the endpoints of $G$ cannot both be breaks. This implies that we can ``color'' slightly outside of the interval $G$, at least on one side. 

\begin{lem}\label{lem:nobreakbothendpoints}
    Suppose that for all $s, t$ and $k \ne 0$, $a_{s} = T^{k}a_{t}$ implies $s \in \{0, 1\}$ or $t \in \{0, 1\}$. Then $a_0$ and $a_1$ are not both breaks.
\end{lem}
\begin{proof}
    By way of contradiction, suppose that both $a_0$ and $a_1$ are breaks. Because $a_{1}$ is a break, by \Cref{lem:charofjumps}, there exist $\sigma, \rho \geq 1$ such that $T^{-\sigma}a_1 \in \mathcal{E}$ and $T^{\rho}a_1 \in \mathcal{E}$. By \Cref{lem:endpointrestriction}, and by the fact that $T^{k}a_{1} \ne a_{1}$ for any $k \ne 0$ by irrationality, we must have that $T^{-\sigma}a_1 = a_0$ or $T^{\rho}a_1 = a_0$.

    If $T^{-\sigma}a_1 = a_0$, let $T^{\rho}a_1 = a_{s}$. Then, as $a_0$ is a break, it is a $\Pre$-jump, so there exists a $\mu \geq 1$ such that $T^{-\mu}a_{0} = a_{t}$ for some $a_{t}$. Because of this, we see that
    \[ a_{s} = T^{\rho}a_1 = T^{\rho + \sigma}a_0 = T^{\rho + \sigma + \mu}a_{t} \]
    Thus, as $\rho, \sigma, \mu \geq 1$, either $s$ or $t$ is in $\{0, 1\}$ by our assumption. However, because of the relations
    \[ T^{\rho}a_1 = a_{s},\ T^{\rho + \sigma}a_0 = a_{s},\ T^{-\mu}a_0 = a_{t},\ T^{-(\mu + \sigma)}a_1 = a_{t} \]
    this cannot be true because substituting in $s = 0, s = 1, t = 0$ or $t = 1$ always results in an equality of the form $T^{k}a_0 = a_0$ or $T^{k}a_1 = a_1$ for $k \ne 0$.  

    Similarly, if $T^{\rho}a_1 = a_0$, let $T^{-\sigma}a_1 = a_{s}$. Then, as $a_0$ is a break, it is a $\Post$-jump, so there exists a $\mu \geq 1$ such that $T^{\mu}a_0 = a_{t}$ for some $a_{t}$. Because of this, we have
    \[ a_{t} = T^{\mu}a_0 = T^{\mu + \rho}a_1 = T^{\mu + \rho + \sigma}a_{s} \]
    so as $\rho, \sigma, \mu \geq 1$, either $s$ or $t$ is in $\{0, 1\}$. Then, because of the relations
    \[ T^{-\sigma}a_1 = a_{s},\ T^{-(\rho + \sigma)}a_0 = a_{s},\ T^{\mu}a_0 = a_{t},\ T^{\mu + \rho}a_1 = a_{t}\]
    this cannot be true by the same reasoning as above. 
\end{proof}

Now, recall our colored set $S$ from \Cref{def:colored}. We again want to show that $S = \T$. It is immediately clear that $G \subseteq S$ by \Cref{lem:charoftraj}. Then, by \Cref{lem:nobreakbothendpoints}, one of the endpoints of $G$ must not be a break, so by \Cref{lem:geomtrim} we can extend $S$ slightly outside of $G$ on one side. The following lemma shows that we can in fact extend $S$ slightly outside of $G$ on both sides. The idea is that a break at one of the endpoints of $G$, say $a_0$, implies it lies on the same $T$-orbit as $a_1$ by \Cref{lem:endpointrestriction}. Thus, the pre- or post-trajectory of $a_1$, which lies in $\trimclo$ as we know we can extend $S$ past $a_1$, must be a factor of the pre- or post-trajectory of $a_0$. Combining this fact with trimming, we can show that either the pre- or post-trajectory of a nearby point to the left of $a_0$ must lie in $\trimclo$. One such case of this argument is depicted in \Cref{fig:colorpossible}.

\begin{lem}\label{lem:colorpossible}
    Suppose that for all $s, t$ and $k \ne 0$, $a_{s} = T^{k}a_{t}$ implies $s \in \{0, 1\}$ or $t \in \{0, 1\}$. Then, for all sufficiently small $\eta > 0$, one has $[a_0 - \eta, a_1 + \eta) \subseteq S$.
\end{lem}
\begin{proof}
    First, recall that if $D_{i} \cap G \ne \emptyset$, then $D_{i} \subseteq S$ by \Cref{lem:charoftraj}. Consider the union of all such intervals that intersect $G$, and let $G \subseteq [d_{L}, d_{R}) \subseteq S$ be this interval. Thus, we can write $d_{L} = a_0 - \eta_L$ and $d_{R} = a_1 + \eta_R$ for some $0 \leq \eta_L, \eta_R < 1$. Now, if either $\eta_L > 0$ or $d_{L}$ is not a break, and if either $\eta_{R} > 0$ or $d_{R}$ is not a break, then using \Cref{lem:geomtrim} to extend $d_{L}$ or $d_{R}$ in the case they are not breaks, we get our desired interval.
    
    Thus, the only cases left to consider are either $d_{L} = a_0$ is a break, $d_{R} = a_1$ is a break, or both. However, by \Cref{lem:nobreakbothendpoints}, both cannot occur, so we only have two cases to consider.
    \medskip
    
    \noindent \textbf{Case 1:} $d_{L} = a_0$ is a break.

    Since $d_{R} = a_1$ cannot also be a break, either $\eta_{R} > 0$ or $d_{R}$ is not a break, which implies we have an interval $[d_{L}, a_1 + \eta') \subseteq S$ with $\eta' > 0$. By \Cref{lem:charofjumps}, there exist integers $1 \leq \sigma \leq \tau^{-}(d_{L})$ and $1 \leq \rho \leq \tau^{+}(d_{L})$ such that $T^{-\sigma}d_{L}, T^{\rho}d_{L} \in \mathcal{E}$. Take $\sigma$ and $\rho$ to be the minimal such integers. By \Cref{lem:endpointrestriction}, and because $T^{k}a_0 \ne a_0$ for any $k \ne 0$, we see that either $T^{-\sigma}d_{L} = a_1$ or $T^{\rho}d_{L} = a_1$. 

    Suppose $T^{-\sigma}d_{L} = a_1$. By minimality of $\sigma$,
    \[ T^{-k}d_{L} \notin \mathcal{E} \text{ for } k = 1, \ldots, \sigma - 1 \]
    so take $\delta_2 > 0$ from \Cref{lem:continuityoftraj}. Then, consider the interval $[d_{L - 1}, d_{L})$ to the left of $d_{L}$, and pick an $x$ in that interval such that $d_{\T}(x, d_{L}) < \min\{\delta_2, \abs{G}\}$. Because of these bounds on $x$, we see that $T^{-\sigma}x \in G$, and $\L(T^{-k}x) = \L(T^{-k}d_{L})$ for $k = 1, \ldots, \sigma - 1$. Now, as
    \[ \Pre(x) = \L(T^{-\sigma + 1}x) \cdots \L(T^{-1}x) = \L(T^{-\sigma + 1}d_{L}) \cdots \L(T^{-1}d_{L})\]
    we see that
    \begin{align*}
        \Pre(d_{L}) &= \L(T^{-\tau^{-}(d_{L}) + 1}d_{L}) \cdots \L(T^{-\sigma}d_{L}) \cdots \L(T^{-1}d_{L})\\
        &= \Pre(T^{-\sigma}d_{L}) \L(T^{-\sigma}d_{L})\Pre(x)\\
        &= \Pre(a_1)\L(a_1)\Pre(x)
    \end{align*}
    Now, since $a_1 \in [d_{L}, a_1 + \eta') \subseteq S$, we see that $\Pre(a_1) \in \trimclo$. Then, because $d_{L} \in G$, $\Pre(d_{L}) \in \trimclo$, so by trimming $\Pre(a_1)$, we have $\Pre(x) \in \trimclo$. Thus, $\Pre([d_{L - 1}, d_{L})) \in \trimclo$, so by \Cref{lem:suff_coloring}, $[d_{L - 1}, d_{L}) \subseteq S$. Therefore, $[d_{L - 1}, a_1 + \eta') \subseteq S$ contains our desired interval since $d_{L - 1} = a_0 - \eta''$ for some $\eta'' > 0$.

    Now, suppose that $T^{\rho}d_{L} = a_1$. By minimality of $\rho$,
    \[ T^{k}d_{L} \notin \mathcal{E} \text{ for }k = 1, \ldots, \rho - 1 \]
    so take $\delta_1 > 0$ from \Cref{lem:continuityoftraj}. Consider the interval $[d_{L - 1}, d_{L})$ to the left of $d_{L}$, and pick an $x$ in that interval such that $d_{\T}(x, d_{L}) < \min\{\delta_1, \abs{G}\}$. Because of the bounds on $x$, we see that $T^{\rho}x \in G$, and $\L(T^{k}x) = \L(T^{k}d_{L})$ for $k = 1, \ldots, \rho - 1$. Now, as
    \[ \Post(x) = \L(Tx) \cdots \L(T^{\rho - 1}x) = \L(Td_{L}) \cdots \L(T^{\rho - 1}d_{L}) \]
    we see 
    \begin{align*}
        \Post(d_{L}) &= \L(Td_{L})\cdots\L(T^{\rho}d_{L})  \cdots \L(T^{\tau^{+}(d_{L}) - 1}d_{L})\\
        &= \Post(x) \L(a_1) \Post(a_1)
    \end{align*}
    Since $a_1 \in [d_{L}, a_1 + \eta') \subseteq S$, we see that $\Post(a_1) \in \trimclo$. Then, as $\Post(d_{L}) \in \trimclo$, by trimming $\Post(a_1)$, we see that $\Post(x) \in \trimclo$. Thus, by \Cref{lem:suff_coloring}, $[d_{L - 1}, d_{L}) \subseteq S$, so $[d_{L - 1}, a_1 + \eta') \subseteq S$ is our desired interval.
    \medskip

    \noindent \textbf{Case 2:} $d_{R} = a_1$ is a break.

    Since $d_{L} = a_0$ cannot also be a break, either $\eta_{L} > 0$, or $d_{L}$ is not a break. Either way, we have an interval $[a_0 - \eta', d_{R}) \subseteq S$ with $\eta' > 0$. Again, by \Cref{lem:charofjumps}, there exist $1 \leq \sigma \leq \tau^{-}(d_{R})$ and $1 \leq \rho \leq \tau^{+}(d_{R})$ such that $T^{-\sigma}d_{R} \in \mathcal{E}$ and $T^{\rho}d_{R} \in \mathcal{E}$. Take $\sigma$ and $\rho$ to be the minimal such integers. By \Cref{lem:endpointrestriction}, and because $T^{k}a_1 \ne a_1$ for any $k \ne 0$, we see that either $T^{-\sigma}d_{R} = a_0$ or $T^{\rho}d_{R} = a_0$.

    Suppose that $T^{-\sigma}d_{R} = a_0$. By minimality of $\sigma$, 
    \[ T^{-k}d_{R} \notin \mathcal{E} \text{ for }k = 1, \ldots, \sigma - 1 \]
    so take $\delta_2 > 0$ from \Cref{lem:continuityoftraj}. Consider the interval $[d_{R - 1}, d_{R})$ that intersects $G$ and take $x \in [d_{R - 1}, d_{R}) \cap G$ so that $d_{\T}(x, d_{R}) = \delta' < \min\{\eta', \delta_2\}$. Since $x \in [d_{R} - \delta', d_{R})$, we see that 
    \[ T^{-\sigma}x \in [T^{-\sigma}d_{R} - \delta', T^{-\sigma}d_{R}) = [a_0 - \delta', a_0), \]
    so $T^{-\sigma}x \notin G$. However, notice that $T^{-\sigma}x \in [a_0 - \eta', d_{R})$ as $d_{\T}(x, d_{R}) < \eta'$. Also, since $d_{\T}(x, d_{R}) < \delta_2$, we see that $\L(T^{-k}x) = \L(T^{-k}d_{R})$ for $k = 1, \ldots, \sigma - 1$. Then, as
    \[ \Pre(d_{R}) = \L(T^{-\sigma + 1}d_{R}) \cdots \L(T^{-1}d_{R}) = \L(T^{-\sigma + 1}x) \cdots \L(T^{-1}x)\]
    we see
    \begin{align*}
        \Pre(x) &= \L(T^{-\tau^{-}(x) + 1}x) \cdots \L(T^{-\sigma}x) \cdots \L(T^{-1}x)\\
        &= \Pre(T^{-\sigma}x)\L(T^{-\sigma}x)\Pre(d_{R})
    \end{align*}
    Then, since $T^{-\sigma}x \in [a_0 - \eta', d_{R})$ and $x \in G$, we see that $\Pre(x), \Pre(T^{-\sigma}x) \in \trimclo$, so $\Pre(d_{R}) \in \trimclo$. Thus, by \Cref{lem:suff_coloring}, $[d_{R}, d_{R + 1}) \subseteq S$, so $[a_0 - \eta', d_{R + 1}) \subseteq S$ contains our desired interval.

    Similarly, suppose that $T^{\rho}d_{R} = a_0$. By minimality of $\rho$, 
    \[ T^{k}d_{R} \notin \mathcal{E} \text{ for }k = 1, \ldots, \rho - 1 \]
    so take $\delta_1 > 0$ from \Cref{lem:continuityoftraj}. Consider the interval $[d_{R - 1}, d_{R})$ that intersects $G$ and take $x \in [d_{R - 1}, d_{R}) \cap G$ so that $d_{\T}(x, d_{R}) = \delta' < \min\{\eta', \delta_1\}$. By the same argument as above, $T^{\rho}x \notin G$, $T^{\rho}x \in [a_0 - \eta', d_{R})$, and $\L(T^{k}x) = \L(T^{k}d_{R})$ for $k = 1, \ldots, \rho - 1$. Then, as
    \[ \Post(d_{R}) = \L(Td_{R})  \cdots \L(T^{\rho - 1}d_{R}) = \L(Tx) \cdots \L(T^{\rho - 1}x)\]
    we see
    \begin{align*}
        \Post(x) &= \L(Tx)  \cdots \L(T^{\rho}x)\cdots \L(T^{\tau^{+}(x) - 1}x)\\
        &= \Post(d_{R}) \L(T^{\rho}x) \Post(T^{\rho}x)
    \end{align*}
    Since $T^{\rho}x \in [a_0 - \eta', d_{R})$ and $x \in G$, we have $\Post(x), \Post(T^{\rho}x) \in \trimclo$, so $\Post(d_{R}) \in \trimclo$. Thus, by \Cref{lem:suff_coloring}, $[d_{R}, d_{R + 1}) \subseteq S$, so $[a_0 - \eta', d_{R + 1}) \subseteq S$ contains our desired interval. 
\end{proof}

We now use the lemmas above to show that the inductive step still holds. That is, we will show that breaks are not an issue with adjacent coloring when they lie on the same $T$-orbit as an endpoint of $G$. The idea is similar to that of the proof of \Cref{lem:colorpossible} (see \Cref{fig:colorpossible}). First, by \Cref{lem:colorpossible}, we can extend $S$ slightly outside $G$ on both sides. Then, suppose that a break, $d$, occurs in between $D_i \subseteq S$ and $D_{i + 1}$. Then, by \Cref{lem:endpointrestriction}, it must lie on the same $T$-orbit as $a_0$ or $a_1$. Consider the case where it lies on an orbit with $a_1$. Then, the pre- or post-trajectory of $a_1$, which lies in $\trimclo$ as $S$ extends past $a_1$, must be a factor of the pre- or post-trajectory of $d$. Combining this fact with trimming, and the fact that a nearby point $x \in D_i \subseteq S$ has trajectories similar to those of $d$, we can show that either the pre- or post-trajectory of $d$ must lie in $\trimclo$. One such case of this argument is depicted in \Cref{fig:geomtrim2}.

\begin{lem}\label{lem:geomtrim2}
    Suppose that for all $s, t$ and $k \ne 0$, $a_{s} = T^{k}a_{t}$ implies $s \in \{0, 1\}$ or $t \in \{0, 1\}$. Then, 
    \[ D_{i} \subseteq S \implies D_{i + 1} \subseteq S.\]
\end{lem}
\begin{proof}
    Suppose that $D_i \subseteq S$, so $\Pre(D_{i}), \Post(D_{i}) \in \trimclo$. First, by \Cref{lem:colorpossible}, there exists an $\eta > 0$ such that $[a_0 - \eta, a_1 + \eta) \subseteq S$.

    If $D_{i + 1} \cap G \ne \emptyset$, then $D_{i + 1} \subseteq S$ by \Cref{lem:charoftraj}, so assume otherwise. Also, if $d_{i + 1}$ is not a break, the lemma holds by \Cref{lem:geomtrim}, so we can assume that it is. Note that $d_{i + 1} \notin G$. By \Cref{lem:charofjumps}, let $1 \leq \sigma \leq \tau^{-}(d_{i + 1})$ and $1 \leq \rho \leq \tau^{+}(d_{i + 1})$ be the minimal integers such that $T^{-\sigma}d_{i + 1} \in \mathcal{E}$ and $T^{\rho}d_{i + 1} \in \mathcal{E}$. Now, by \Cref{lem:endpointrestriction}, we have four cases to consider: $T^{-\sigma}d_{i + 1} = a_1$, $T^{\rho}d_{i + 1} = a_1$, $T^{-\sigma}d_{i + 1} = a_0$ and $T^{\rho}d_{i + 1} = a_0$. Before we go into each case, since $T^{j}d_{i + 1} \notin \mathcal{E}$ for $j = 1, \ldots, \rho - 1$ and $T^{-k}d_{i + 1} \notin \mathcal{E}$ for $1 \leq k \leq \sigma - 1$, let $\delta_1, \delta_2 > 0$ be as in \Cref{lem:continuityoftraj}, respectively. Finally, let $\delta_3 = \abs{G}$, and let $\delta = \min\{\eta, \delta_1, \delta_2, \delta_3\}$. Now, pick $x \in D_{i} = [d_{i}, d_{i + 1})$ such that $d_{\T}(x, d_{i + 1}) < \delta$. This will be a useful representative of $D_{i}$.
    \medskip

    \noindent \textbf{Case 1:} $T^{-\sigma}d_{i + 1} = a_1$.

    Since $T^{-\sigma}x \in [T^{-\sigma}d_{i + 1} - \delta, T^{-\sigma}d_{i + 1}) = [a_1 - \delta, a_1)$, we see that $T^{-\sigma}x \in G$. Also, as $d_{\T}(x, d_{i + 1}) < \delta_2$, $\L(T^{-k}x) = \L(T^{-k}d_{i + 1})$ for $k = 1, \ldots, \sigma - 1$. Then, since
    \[ \Pre(x) = \L(T^{-\sigma + 1}x) \cdots \L(T^{-1}x) = \L(T^{-\sigma + 1}d_{i + 1}) \cdots \L(T^{-1}d_{i + 1})\]
    we see that
    \begin{align*}
        \Pre(d_{i + 1}) &= \L(T^{-\tau^{-}(d_{i + 1}) + 1}d_{i + 1}) \cdots \L(T^{-\sigma}d_{i + 1}) \cdots \L(T^{-1}d_{i + 1})\\
        &= \Pre(T^{-\sigma}d_{i + 1})\L(T^{-\sigma}d_{i + 1})\Pre(x)\\
        &= \Pre(a_1)\L(a_1)\Pre(x)
    \end{align*}
    Now, $\Pre(x)$ and $\Pre(a_1)$ are in $\trimclo$ since $a_1, x \in S$, and since $d_{i + 1} \notin G$, by \Cref{lem:charoftraj}
    \[ \Pre(d_{i + 1})\L(d_{i + 1})\Post(d_{i + 1}) = \Pre(a_1)\L(a_1)\Pre(x)\L(d_{i + 1})\Post(d_{i + 1}) \in W_{G}\]
    Thus, by trimming $\Pre(a_1)$ and then $\Pre(x)$, we see that $\Post(d_{i + 1}) \in \trimclo$, so $D_{i + 1} \subseteq S$ by \Cref{lem:suff_coloring}.
    \medskip

    \noindent \textbf{Case 2:} $T^{\rho}d_{i + 1} = a_1$.

    Again, as $T^{\rho}x \in [T^{\rho}d_{i + 1} - \delta, T^{\rho}d_{i + 1}) = [a_1 - \delta, a_1)$, we see that $T^{\rho}x \in G$. Also, as $d_{\T}(x, d_{i + 1}) < \delta_1$, $\L(T^{k}x) = \L(T^{k}d_{i + 1})$ for $k = 1, \ldots, \rho - 1$. Since
    \[ \Post(x) = \L(Tx) \cdots \L(T^{\rho - 1}x) = \L(Td_{i + 1}) \cdots \L(T^{\rho - 1}d_{i + 1})\]
    we see that
    \begin{align*}
        \Post(d_{i + 1}) &= \L(Td_{i + 1}) \cdots \L(T^{\rho}d_{i + 1}) \cdots \L(T^{\tau^{+}(d_{i + 1})- 1}d_{i + 1})\\
        &= \Post(x)\L(T^{\rho}d_{i + 1})\Post(T^{\rho}d_{i + 1})\\
        &= \Post(x)\L(a_1)\Post(a_1)
    \end{align*}
    Now, $\Post(x)$ and $\Post(a_1)$ are in $\trimclo$ since $a_1, x \in S$, and since $d_{i + 1} \notin G$, by \Cref{lem:charoftraj}
    \[ \Pre(d_{i + 1})\L(d_{i + 1})\Post(d_{i + 1}) = \Pre(d_{i + 1})\L(d_{i + 1})\Post(x) \L(a_1)\Post(a_1) \in W_{G}\]
    Thus, by trimming $\Post(a_1)$ and then $\Post(x)$, we see that $\Pre(d_{i + 1}) \in \trimclo$, so $D_{i + 1} \subseteq S$ by \Cref{lem:suff_coloring}. 
    \medskip

    \noindent \textbf{Case 3:} $T^{-\sigma}d_{i + 1} = a_0$.

    Now, as $T^{-\sigma}x \in [T^{-\sigma}d_{i + 1} - \delta, T^{-\sigma}d_{i + 1}) = [a_0 - \delta, a_0)$, we see that $T^{-\sigma}x \notin G$. Also, as $d_{\T}(d_{i + 1}, x) < \delta_2$, we see that $\L(T^{-k}x) = \L(T^{-k}d_{i + 1})$ for $k = 1, \ldots, \sigma - 1$. Since
    \[ \Pre(d_{i + 1}) = \L(T^{-\sigma + 1}d_{i + 1}) \cdots \L(T^{-1}d_{i + 1}) = \L(T^{-\sigma + 1}x) \cdots \L(T^{-1}x)\]
    we see that
    \begin{align*}
        \Pre(x) &= \L(T^{-\tau^{-}(x) + 1}x) \cdots \L(T^{-\sigma}x) \cdots \L(T^{-1}x)\\
        &= \Pre(T^{-\sigma}x)\L(T^{-\sigma}x)\Pre(d_{i + 1})
    \end{align*}
    Then, since $d_{\T}(x, d_{i + 1}) < \eta$, we have $T^{-\sigma}x \in [a_0 - \eta, a_1 + \eta) \subseteq S$, so $\Pre(T^{-\sigma}x) \in \trimclo$. Since $\Pre(x) \in \trimclo$ by assumption, we see that $\Pre(d_{i + 1}) \in \trimclo$, so $D_{i +1} \subseteq S$ by \Cref{lem:suff_coloring}.
    \medskip

    \noindent \textbf{Case 4:} $T^{\rho}d_{i + 1} = a_0$.

    Again, as $T^{\rho}x \in [T^{\rho}d_{i + 1} - \delta, T^{\rho}d_{i + 1}) = [a_0 - \delta, a_0)$, $T^{\rho}x \notin G$. Then, as $d_{\T}(x, d_{i + 1}) < \delta_1$, $\L(T^{k}d_{i + 1}) = \L(T^{k}x)$ for $k = 1, \ldots, \rho - 1$. As $T^{\rho}d_{i + 1} = a_0 \in G$, 
    \[ \Post(d_{i + 1}) = \L(Td_{i + 1}) \cdots \L(T^{\rho - 1}d_{i + 1}) = \L(Tx) \cdots \L(T^{\rho - 1}x)\]
    so we see that
    \begin{align*}
        \Post(x) &= \L(Tx) \cdots \L(T^{\rho}x) \cdots \L(T^{\tau^{+}(x) - 1}x)\\
        &= \Post(d_{i + 1})\L(T^{\rho}x)\Post(T^{\rho}x)
    \end{align*}
    Then, since $d_{\T}(x, d_{i + 1}) < \eta$, we have $T^{\rho}x \in [a_0 - \eta, a_1 + \eta) \subseteq S$, so $\Post(T^{\rho}x) \in \trimclo$. Then, as $\Post(x) \in \trimclo$ by assumption, $\Post(d_{i + 1}) \in \trimclo$, so $D_{i + 1} \subseteq S$ by \Cref{lem:suff_coloring}.

    Thus, we have in all cases that $D_{i + 1} \subseteq S$, so we are done.
\end{proof}

Now, with the inductive step, we can prove Theorem B as mentioned in the introduction in the same fashion as Theorem A. We will also show an immediate corollary of this theorem. Note again that, although the statement looks different from the one in the introduction, the condition that $a_{s} = T^{k}a_{t}$ for $k \ne 0$ implies $s \in \{0, 1\}$ or $t \in \{0, 1\}$ is equivalent to the condition that interior endpoints lie on pairwise distinct $T$-orbits. 

\begin{thm}[Theorem~B]\label{thm:thmB}
    If for all $s, t$ and $k \ne 0$, $a_{s} = T^{k}a_{t}$ implies $s \in \{0, 1\}$ or $t \in \{0, 1\}$, then $\varepsilon \in \Trim^{\infty}(W_{G})$.
\end{thm}
\begin{proof}
    As in the proof of \Cref{thm:thmA}, we will show that for all intervals $D_i$, $D_i \subseteq S$. Since one of these intervals must contain $T^{-1}(a_0)$ and $\Post(T^{-1}a_0) = \varepsilon$, this gives $\varepsilon \in \trimclo$.

    First, as the $D_i$ partition the circle, at least one of these intervals, say $D_j$, must intersect $G$, which, by \Cref{lem:charoftraj}, implies $D_j \subseteq S$. Then, by induction using \Cref{lem:geomtrim2}, $D_i \subseteq S$ for all $i$. 
\end{proof}

Finally, we give a short but interesting corollary of \Cref{thm:thmB}.

\begin{cor}[Corollary~C]\label{cor:corC}
    If $\mathcal{E} = \{a_0, a_1, a_2\}$, then $\varepsilon \in \trimclo$. 
\end{cor}
\begin{proof}
    The condition $a_{s} = T^{k}a_{t}$ for $k \ne 0$ implies $s \in \{0, 1\}$ or $t \in \{0, 1\}$ holds by the pigeonhole principle and the fact that $a_{s} \ne T^{k}a_{s}$ for $k \ne 0$. 
\end{proof}

\section{Additional Results}\label{sec:addresults}

In this section, we will prove some additional results that follow from our proof techniques.

\begin{prop}\label{prop:shortcoincidence}
    Suppose that for all $s, t$ and $k \ne 0$, $a_s = T^{k}a_t$ implies $k = \pm 1$. Then, $\varepsilon \in \trimclo$. 
\end{prop}
\begin{proof}
    We will show that in this case, $\T$ has no breaks. Then, $\varepsilon \in \trimclo$ follows from the argument for \Cref{thm:thmA}.

    Suppose that $d$ is a break. Then, by \Cref{lem:charofjumps}, there exist $\sigma, \rho \geq 1$ for which $T^{-\sigma}d = a_s$ and $T^{\rho}d = a_{t}$ for some $a_s, a_t \in \mathcal{E}$. This implies that $T^{-\rho}a_t = d = T^{\sigma}a_s$, so $a_t = T^{\rho + \sigma}a_s$. By our assumption, this implies $\rho + \sigma = \pm 1$, but we must have that $\rho + \sigma > 1$, which is a contradiction. Thus, $d$ cannot be a break.

\end{proof}

\begin{prop}\label{prop:longcoincidence}
    Let $\tau_{m} := \max\{\tau^{+}(x) \colon x \in G\}$ denote the maximum return time. If, for all $s, t$ and $k \ne 0$, $a_s = T^{k}a_t$ implies $\abs{k} > \tau_m$, then $\varepsilon \in \trimclo$. 
\end{prop}
\begin{proof}
    We will show that $\T$ has no breaks outside of $G$.

    Suppose that $d$ is a break and $d \notin G$. Then, by \Cref{lem:charofjumps}, we can find $1 \leq \sigma \leq \tau^{-}(d)$ and $1 \leq \rho \leq \tau^{+}(d)$ such that $T^{-\sigma}d = a_s$ and $T^{\rho}d = a_t$ for some $a_s, a_t \in \mathcal{E}$. Then, we have that $a_{t} = T^{\rho + \sigma}a_s$, which, by our assumption, implies that $\abs{\sigma + \rho} > \tau_m$. However, as $d \notin G$, by \Cref{lem:propofroot}\eqref{it:tau-decomp}, we see that
    \[ 2 \leq \sigma + \rho \leq \tau^{+}(d) + \tau^{-}(d) = \tau^{+}(\rt_{G}(d)) \leq \tau_m\]
    which implies that $\abs{\sigma + \rho} \leq \tau_m$, a contradiction.

    Thus, no breaks outside of $G$ exist. Then, as the inductive process described in the proof of \Cref{thm:thmA} only halts at breaks outside of $G$, this process does not halt until $\T = S$, which implies that $\varepsilon \in \trimclo$. 

\end{proof}

\section{Constructing a General Counterexample}\label{sec:construct_counter}

In this section, we will show that, for any $\alpha \in \R \setminus \Q$, there exist $a_0, a_1, a_2, a_3 \in \T$ such that $\varepsilon$ is not contained in the trim closure of the associated set of return words. Recall that we may assume $\alpha \in [0, 1)$. We start by considering when $\alpha < 1/2$.

Our construction will let $a_0 = 0$ and $a_1 = \alpha$, so that $G = [0, \alpha)$, which has the useful property that there are only two return times, which differ by one.

\begin{lem}\label{lem:two_return_words}
    Let $\alpha < 1/2$, $G = [0, \alpha)$, and $q = \floor{1/\alpha}$. Then the return times of a point in $G$ are
    \[ \tau^{+}(x) = \begin{cases} q & \text{if } x \in [1 - q\alpha, \alpha), \\ q + 1 & \text{if } x \in [0, 1 - q\alpha). \end{cases} \]
\end{lem}
\begin{proof}
    First, we check that $0 < 1 - q\alpha < \alpha$ so these intervals are well defined. By irrationality of $\alpha$ and the definition of $\floor{\cdot}$,
    \[ (\floor{1/\alpha} + 1)\alpha > 1 > \floor{1/\alpha}\alpha\]
    so
    \[ 0 < 1 - \floor{1/\alpha}\alpha < \alpha\]
    Now, since $\alpha < 1/2$, we see that $q \geq 2$. Then, for all $x \in [0, \alpha)$, we see that, for $0 < j < q$,
    \[ \alpha \leq x + j\alpha < (1 + j)\alpha \leq \floor{1/\alpha}\alpha < 1\]
    so $\tau^{+}(x) \geq q$. 
    
    For $x \in [1 - q\alpha, \alpha)$, we see that 
    \[ T^{q}(x) \in [0, T^{q}(\alpha)) \subseteq G \]
    as $\abs{[0, T^{q}(\alpha))} < \alpha$, so $\tau^{+}(x) = q$. Then, for $x \in [0, 1 - q\alpha)$, 
    \[ T^{q}(x) \in [T^{q}(0), 1) \]
    which is disjoint from $G$ as $T^{q}(0) > \alpha$, so as 
    \[ T^{q + 1}(x) \in [T^{q + 1}(0), \alpha) \subseteq G \]
    we have $\tau^{+}(x) = q + 1$, which was to be shown.
\end{proof}

\begin{figure}[htbp]
\centering
\begin{tikzpicture}[x=0.74cm, y=1cm]
 
  \fill[Gorange!30] (0,0) rectangle (2,0.45);
  \fill[gray!6]   (2,0) rectangle (8,0.45);
  \fill[gray!22]  (8,0) rectangle (9,0.45);
  \fill[gray!40]  (9,0) rectangle (10,0.45);
  \draw (0,0) rectangle (10,0.45);
  \foreach \t in {2, 8, 9} \draw (\t,0) -- (\t,0.45);
  \fill[Gorange!12] (10,0) rectangle (12,0.45);
  \draw[dashed] (10,0.45) -- (12,0.45) -- (12,0) -- (10,0);
  \draw[densely dotted, thick] (1,0) -- (1,0.45);
  \node at (1.5,0.225) {$G$};
  \node at (5,0.225) {$\mathtt{a}$};
  \node at (8.5,0.225) {$\mathtt{b}$};
  \node at (9.5,0.225) {$\mathtt{c}$};
  \node[text=Gorange!80!black] at (11,0.225) {$G$};
  \foreach \t/\s in {0/0, 2/\alpha, 8/1-\alpha, 9/q\alpha, 10/1, 12/1+\alpha}
    \node[lab, above] at (\t,0.45) {$\s$};
  \foreach \t in {0, 2, 8, 9, 10, 12} \draw[gray!60, dashed] (\t,0) -- (\t,-4.3);
 
  \draw[gray!50] (0,-1.5) -- (12,-1.5);
  \node[inG] (a0) at (0,-1.5) {};
  \node[pt] (a1) at (2,-1.5) {};
  \node[pt] (a2) at (4,-1.5) {};
  \node at (5.5,-1.5) {$\cdots$};
  \node[pt] (a3) at (7,-1.5) {};
  \node[pt] (a4) at (9,-1.5) {};
  \node[inG] (a5) at (11,-1.5) {};
  \foreach \a/\b in {a0/a1, a1/a2, a3/a4, a4/a5} \draw[stp] (\a) to[bend left=40] (\b);
  \draw[stp, dashed] (a2) to[bend left=30] (4.9,-1.5);
  \draw[stp, dashed] (6.1,-1.5) to[bend left=30] (a3);
  \foreach \n/\l/\v in {a1/a/\alpha, a2/a/2\alpha, a3/a/(q-1)\alpha, a4/c/q\alpha}{
    \node[lab, below=2pt, fill=white] (L\n) at (\n.south) {$\mathtt{\l}$};
    \node[tiny, fill=white, text=gray!70!black, below=0pt] at (L\n.south) {$\v$};}
  \node[lab, below=2pt, fill=white] at (a0.south) {$0$};
  \node[tiny, fill=white, text=gray!70!black, below=2pt] at (a5.south) {$(q+1)\alpha$};
  \draw[mbrc] (1.8,-2.5) -- (7.2,-2.5) node[midway, below=4pt, tiny] {$q - 1$ letters $\mathtt{a}$};
  \node[lab, anchor=west] at (12.4,-1.5) {$w_G(0) = \mathtt{a}^{q-1}\mathtt{c}$};
 
  \draw[gray!50] (0,-4.0) -- (12,-4.0);
  \node[inG] (b0) at (1,-4.0) {};
  \node[pt] (b1) at (3,-4.0) {};
  \node at (4.5,-4.0) {$\cdots$};
  \node[pt] (b2) at (6,-4.0) {};
  \node[pt] (b3) at (8,-4.0) {};
  \node[inG] (b4) at (10,-4.0) {};
  \foreach \a/\b in {b0/b1, b2/b3, b3/b4} \draw[stp] (\a) to[bend left=40] (\b);
  \draw[stp, dashed] (b1) to[bend left=30] (3.9,-4.0);
  \draw[stp, dashed] (5.1,-4.0) to[bend left=30] (b2);
  \foreach \n/\l/\v in {b1/a/1-(q-1)\alpha, b2/a/1-2\alpha, b3/b/1-\alpha}{
    \node[lab, below=2pt, fill=white] (L\n) at (\n.south) {$\mathtt{\l}$};
    \node[tiny, fill=white, text=gray!70!black, below=0pt] at (L\n.south) {$\v$};}
  \node[lab, below=2pt, fill=white] at (b0.south) {$1-q\alpha$};
  \node[tiny, fill=white, text=gray!70!black, below=2pt] at (b4.south) {$1$};
  \draw[mbrc] (2.8,-5.0) -- (6.2,-5.0) node[midway, below=4pt, tiny] {$q - 2$ letters $\mathtt{a}$};
  \node[lab, anchor=west] at (12.4,-4.0) {$w_G(1-q\alpha) = \mathtt{a}^{q-2}\mathtt{b}$};
\end{tikzpicture}
\caption{The partition of \Cref{prop:counterexample_construction} for $\alpha < 1/2$, with $q = \lfloor 1/\alpha \rfloor$ (not to scale). The circle is unrolled, so each application of $T$ is a shift by $\alpha$ to the right, and $[1, 1 + \alpha)$ is a second copy of $G$. The dotted line splits $G$ at $1 - q\alpha$ into the two pieces on which $w_G$ is constant, and the orbits of $0$ and $1 - q\alpha$ give the two return words $\mathtt{a}^{q-1}\mathtt{c}$ and $\mathtt{a}^{q-2}\mathtt{b}$.}
\label{fig:construction}
\end{figure}
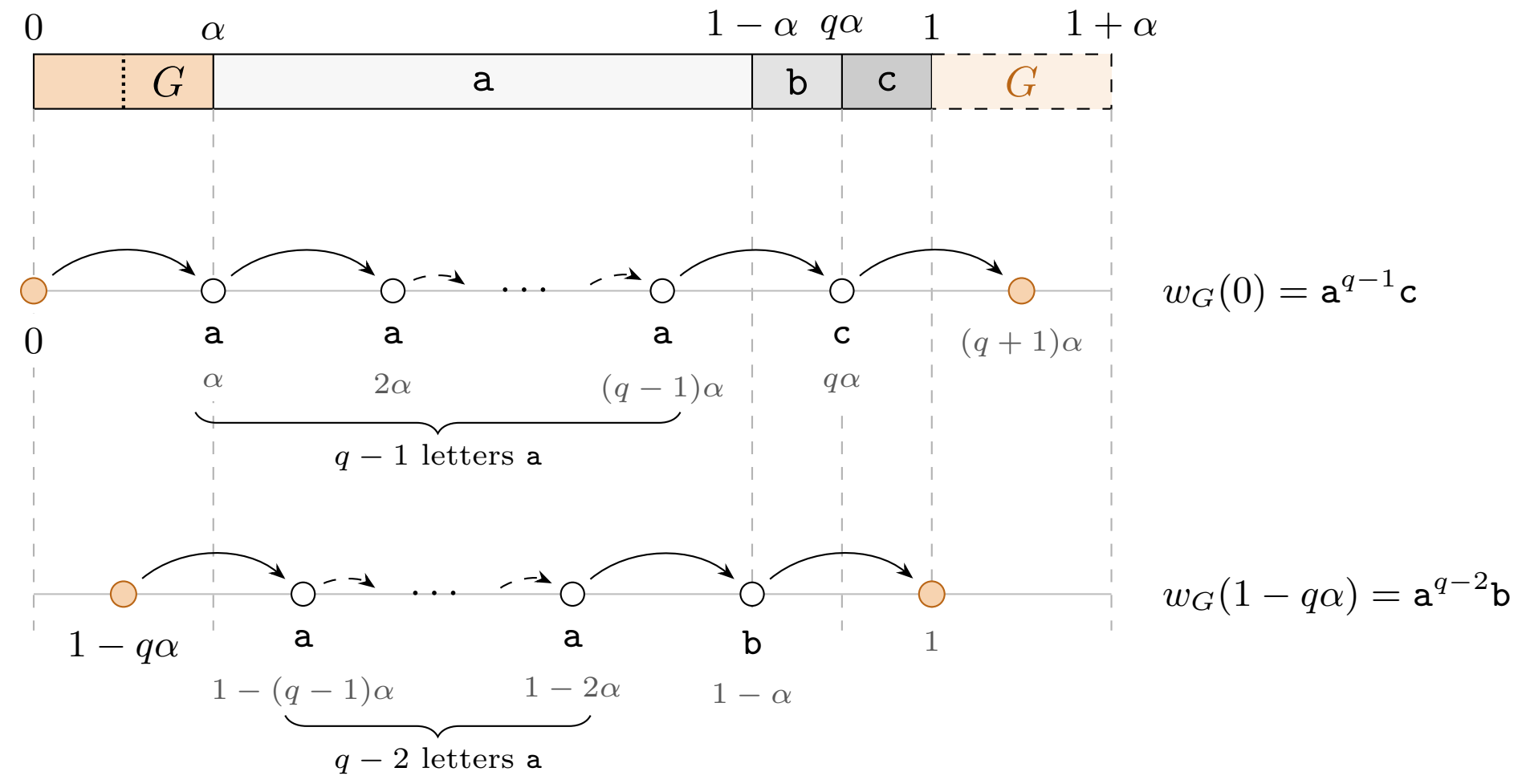

Now, we are able to construct the counterexample. See \Cref{fig:construction} for the general idea of the construction.

\begin{prop}\label{prop:counterexample_construction}
    Let $\alpha \in [0, 1) \setminus \Q$. Then, there exist $a_0, a_1, a_2, a_3 \in \T$ such that, if $W_{G}$ is the collection of return words of $G = [a_0, a_1)$ under $T$, then $\varepsilon \notin \trimclo$. 
\end{prop}
\begin{proof}
    First, suppose $\alpha < 1/2$. Let $q = \floor{1/\alpha}$ and let
    \[ a_0 = 0,\ a_1 = \alpha,\ a_2 = 1 - \alpha,\ \text{ and } a_3 = q\alpha \]
    so that $G = [0, \alpha)$. We will show that $\varepsilon \notin \trimclo$.
    
    We need to check that this is a well-defined partition of $\T$, which is to check that $a_1 < a_2 < a_3 < 1$. Since $\alpha < 1/2$, we see that 
    \[ a_1 = \alpha < 1/2 < 1 -\alpha = a_2 < 1 \]
    Then, as $\floor{1/\alpha}\alpha < 1$,
    \[ (\floor{1/\alpha} + 1)\alpha > 1 \implies \floor{1/\alpha}\alpha > 1 - \alpha \implies 1 > a_3 > a_2\]
    so we indeed have $0 = a_0 < a_1 < a_2 < a_3 < 1$.

    Now, we show that there are at most two return words. To do this, define
    \[ x_k = T^{-j_k}(a_k) \]
    where $j_k$ is the smallest positive integer such that $T^{-j_k}(a_k) \in G$. We will compute these.
    
    Since $T^{q}(1 - q\alpha) = 0$ and $\tau^{+}(1 - q\alpha) = q$ by \Cref{lem:two_return_words}, we have 
    \[ T^{-j}(0) = T^{q - j}(1 - q\alpha) \notin G \quad \text{for }1 \leq j < q \]
    so, as $T^{-q}(0) = 1 - q\alpha \in G$, we see that $x_0 = 1 - q\alpha$. Also, as $T^{-1}(\alpha) = 0$, we see that $x_1 = 0$.
    
    Then, as $T^{q - 1}(1 - q\alpha) = 1 - \alpha = a_2$, and $\tau^{+}(1 - q\alpha) = q$ by \Cref{lem:two_return_words}, we see that 
    \[ T^{-j}(1 - \alpha) = T^{q - j - 1}(1 - q\alpha) \notin G\quad\text{for } 1 \leq j < q - 1 \]
    so, as $T^{-(q - 1)}(1 - \alpha) = 1 - q\alpha$, we have $x_2 = 1 - q\alpha$. 
    
    Finally, as $T^{q}(0) = q\alpha = a_3$ and $\tau^{+}(0) = q + 1 > q$ by \Cref{lem:two_return_words}, we have
    \[ T^{-j}(q\alpha) = T^{q - j}(0) \notin G\quad\text{for } 1 \leq j < q \]
    so, as $T^{-q}(q\alpha) = 0$, we have $x_3 = 0$.
    
    Thus, we get $x_0 = x_2 = 1 - q\alpha$ and $x_1 = x_3 = 0$, so by \Cref{lem:partitionOfG}, $w_{G}$ is constant on each of
    \[ [0, 1 -q\alpha) \quad \text{ and } \quad [1 - q\alpha, \alpha)\]
    Therefore, $W_{G}$ has at most two elements. 

    Now, we compute $W_{G}$, which is to find $w_{G}(0)$ and $w_{G}(1 - q\alpha)$. Let $\mathtt{a, b, c}$ be the letters corresponding to the intervals $[a_1, a_2)$, $[a_2, a_3)$, $[a_3, 1)$, respectively. We see that
    \[ T^{q - 1}(1 - q\alpha) = 1 - \alpha \in [a_2, a_3)\]
    \[ T^{q}(1 - q\alpha) = 0 \in G\]
    and
    \[ \alpha < T^{j}(1 - q\alpha) < 1 - \alpha \implies T^{j}(1 - q\alpha) \in [a_1, a_2)\quad\text{for } 1 \leq j < q - 1\]
    so $w_{G}(1 - q\alpha)$ is of the form $\mathtt{a}^{q - 2}\mathtt{b}$.
    
    Then, as $\tau^{+}(0) = q + 1$,
    \[ T^{q}(0) = q\alpha \in [a_3, 1)\]
    \[ T^{q + 1}(0) \in G\]
    and
    \[ \alpha \leq T^{j}(0) \leq (q - 1)\alpha < 1 - \alpha \implies T^{j}(0) \in [a_1, a_2)\quad\text{for } 1 \leq j \leq q - 1\]
    since $q > 1$ and $q\alpha < 1$. Thus, $w_{G}(0)$ is of the form $\mathtt{a}^{q - 1}\mathtt{c}$.

    Thus, we see that $W_{G} = \{\mathtt{a}^{q-2}\mathtt{b}, \mathtt{a}^{q-1}\mathtt{c}\}$. Note that $\mathtt{a}^{q-2}\mathtt{b}$ is not a prefix of $\mathtt{a}^{q-1}\mathtt{c}$ as their $(q-1)$th letters disagree, nor a suffix, as their last letters differ. Thus, $\trimclo = \{\mathtt{a}^{q-2}\mathtt{b}, \mathtt{a}^{q-1}\mathtt{c}\}$, and as both of these words have nonzero length, $\varepsilon \notin \trimclo$.

    Finally, consider $\alpha > 1/2$. Let $\beta = 1 - \alpha < 1/2$. If $T_{\alpha}$ and $T_{\beta}$ are the irrational rotations corresponding to $\alpha$ and $\beta$, notice that
    \[ T_{\beta} = T_{\alpha}^{-1}. \]
    Let $q = \floor{1/\beta}$, and take the corresponding construction
    \[ a_0 = 0,\ a_1 = \beta,\ a_2 = 1- \beta,\ \text{ and } a_3 = q\beta\]
    so that $G = [0, \beta)$, with letters $\mathtt{a, b, c}$ assigned as before. Let $x \in G$, and suppose $\tau \geq 1$ is the minimal integer with $T_{\alpha}^{\tau}(x) \in G$. Since $T_{\beta}^{k}(T_{\alpha}^{\tau}(x)) = T_{\alpha}^{\tau - k}(x)$, which is not in $G$ for $1 \leq k < \tau$, and equals $x \in G$ for $k = \tau$, the return time of $T_{\alpha}^{\tau}(x)$ under $T_{\beta}$ is also $\tau$. Thus, the return word of $x$ under $T_{\alpha}$ can be computed by finding the return word of $T_{\alpha}^{\tau}x$ under $T_{\beta}$ and reversing it, since
    \begin{align*}
        w_{G}(x) &= \L(T_{\alpha}x)\L(T_{\alpha}^2x)\cdots\L(T_{\alpha}^{\tau - 1}x)\\
        &= \L(T_{\beta}^{\tau - 1}(T_{\alpha}^{\tau}x))\L(T_{\beta}^{\tau - 2}(T_{\alpha}^{\tau}x))\cdots \L(T_{\beta}(T_{\alpha}^{\tau}x))
    \end{align*}    
    Thus, return words of $G$ under $T_{\alpha}$ are just reversals of return words of $G$ under $T_{\beta}$. By the same argument with $\alpha$ and $\beta$ swapped, return words of $G$ under $T_{\beta}$ are reversals of return words of $G$ under $T_{\alpha}$. Thus, by the above, under $T_{\alpha}$,
    \[ W_{G} = \{\mathtt{b}\mathtt{a}^{q - 2}, \mathtt{c}\mathtt{a}^{q - 1}\}\]
    Again, we see that $\mathtt{b}\mathtt{a}^{q - 2}$ is neither a prefix nor a suffix of $\mathtt{c}\mathtt{a}^{q - 1}$, so $\varepsilon \notin \trimclo = \{\mathtt{b}\mathtt{a}^{q - 2}, \mathtt{c}\mathtt{a}^{q - 1}\}$.
\end{proof}

\section{Applications to Spectral Theory}
\label{sec:app}

Let $w\in \mathcal{A}^\Z$ be an infinite word in a finite alphabet $\mathcal{A}$ and fix some letter $s\in \mathcal{A}$. A word $u$ which does not contain the letter $s$ is called a return word of $s$ if $w$ contains the factor $sus$. Let $W_s(w)$ denote the set of return words. Throughout, we assume that $w$ factors completely into return words of finite length.

Let $u=\ell_1 \cdots\ell_n$ be a finite word and $V:\mathcal{A}\to \R$ be a potential. A finite Schrödinger operator with Dirichlet boundary conditions then corresponds to the tridiagonal matrix
\[ H_{u}(V)=\begin{pmatrix}
V(\ell_1)& 1 & & & \\
1 & V(\ell_2) & 1 & & \\
 & 1 & \ddots & \ddots &  \\
   &  & \ddots& \ddots & 1\\
 
 & & &1 & V(\ell_n)
\end{pmatrix}. \]
For the empty word we will use the convention $\operatorname{spec}H_\varepsilon(V)=\varnothing$. 

\subsection{Trimming and unique continuation}

We can now consider the applications of the trimming rules to unique continuation (see Definition~\ref{def:app_uc}). Since two consecutive sites form sufficient initial conditions for the difference equation, unique continuation trivially holds if $w$ contains two consecutive occurrences of $s$. More generally, we can characterize unique continuation in terms of finite-dimensional eigenvalue problems:
\begin{prop}\label{prop:app_blocks}
    Fix $V:\mathcal A\to\R$, $E\in\R$, and suppose that $W_s(w)$ is a collection of finite words. There is a nonzero solution of
    \eqref{eq:app_equation} vanishing at $s$ if and only if
    \begin{equation}\label{eq:app_common_spectrum}
        E\in\bigcap_{u\in W_s(w)}\operatorname{spec}H_u(V).
    \end{equation}
    Consequently, $w$ satisfies unique continuation at $s$ if and only
    if this intersection is empty for the given $V$.
\end{prop}

Before we prove this, let us first record the relation between trimming and the spectral problem:
\begin{lem}\label{lem:app_gluing}
    Let $w_1,w_2,w_3$ be finite words and let $\ell\in\mathcal A$ be a letter, and suppose that $w_1 \ell w_2=w_3$. If $E\in \R$ is an eigenvalue of any two of the three matrices $H_{w_1}(V)$, $H_{w_2}(V)$ or $H_{w_3}(V)$, then it is also an eigenvalue of the third.
\end{lem}
\begin{proof}
Suppose first that all three words are nonempty. 
If $H_{w_1}(V)$ and $H_{w_2}(V)$ have non-trivial eigenvectors $\phi_1,\phi_2$ for energy $E$, then there is the unique constant $\lambda=-\phi_1(|w_1|)/\phi_2(1)$ such that $(\phi_1,0, \lambda\phi_2)$ satisfies the Schrödinger equation with Dirichlet boundary conditions and is therefore an eigenvector of $H_{w_3}(V)$. 

Suppose that $H_{w_1}(V)$ and $H_{w_3}(V)$ have non-trivial eigenvectors $\phi_1,\phi_3$ for energy $E$. Up to scaling, the difference equation has a unique solution for the given Dirichlet boundary condition, hence there is some factor $\lambda\in \R$ such that the first $|w_1|$ entries of $\phi_3$ are $\lambda \phi_1$. Applying the eigenvalue equation for $H_{w_1}(V)$, the $(|w_1|+1)$-th entry of $\phi_3$ vanishes. One can then check that $\phi_3$ has the form $\phi_3=(\lambda \phi_1, 0, \phi_2)$ with $\phi_2$ an eigenvector of $H_{w_2}(V)$ of energy $E$.

The last case, where $H_{w_2}(V)$ and $H_{w_3}(V)$ have a common eigenvalue, follows by exchanging the roles of $w_1$ and $w_2$.

Finally, we argue that the statement of the lemma is already vacuous if any of the words $w_1,w_2,w_3$ are empty. At most one can be empty and it cannot be $w_3$. Up to exchanging the roles of $w_1$ and $w_2$ the only possibly non-trivial case is where $w_1$ and $w_3$ have a common eigenvalue but $w_2$ is empty, i.e., $w_3=w_1\ell$. Then the above argument shows that $(\phi_1,0)$ is an eigenvector of $H_{w_3}(V)$. However, by the difference equation a non-trivial Dirichlet eigenvector cannot vanish on the first or last site as that would extend to a solution on $\Z$ that vanishes on two consecutive sites. By contradiction we conclude that $H_{w_1}(V)$ and $H_{w_3}(V)$ cannot actually share an eigenvalue.
\end{proof}

\begin{proof}[Proof of \Cref{prop:app_blocks}]
If there exists a nonzero solution $\psi$ of the Schrödinger equation, then it cannot vanish on two consecutive sites. If $\psi$ is non-trivial and vanishes at $s$, then accordingly no return word can be empty. The restrictions of $\psi$ to any return word $u$ are therefore nonzero and eigenvectors of $H_{u}(V)$ of the same energy $E$.

For the converse, observe that for any three consecutive words $u_1,u_2,u_3$ such that $H_{u_i}(V)$ have eigenvectors $\psi_i$ of energy $E$ one can combine those into an eigenvector of the form $(\lambda \psi_1,0, \psi_2,0,\mu \psi_3)$ of $H_{u_1su_2su_3}(V)$ with some real numbers $\lambda,\mu$. Starting with some consecutive return words $u_1,u_2,u_3$ this longer word $u_1su_2su_3$ is by definition again a factor of $w$. We can therefore iterate this construction outwards in both directions to eventually obtain a solution of the Schrödinger equation which vanishes at $s$.
\end{proof}
For another equivalent characterization we now show that it is in fact enough to consider words that are terminal with respect to trimming. Let $W$ be a nonempty finite set of words. A word $t\in \Trim^\infty(W)$ is called \emph{terminal} if there
are no $w_1,w_2\in \Trim^\infty(W)$ and $\ell\in\mathcal A$ such that
\[
    t=w_1\ell w_2.
\]
Equivalently, $t$ cannot be shortened by trimming with a word in the full
trim closure. Denote the set of terminal words by $\mathcal T(W)$. If the empty word is in the trim closure then by definition $\mathcal T(W)=\{\varepsilon\}$, as any word can be trimmed further using $\varepsilon$.

\begin{prop}\label{prop:app_terminal}
    For every nonempty finite set of words $W$ and every potential $V$,
    \begin{equation}\label{eq:app_terminal_spectra}
        \bigcap_{u\in W}\operatorname{spec}H_u(V)
        =\bigcap_{u\in\Trim^\infty(W)}\operatorname{spec}H_u(V)
        =\bigcap_{t\in\mathcal T(W)}\operatorname{spec}H_t(V).
    \end{equation}
\end{prop}
\begin{proof}
    By \Cref{lem:app_gluing}, trimming or adjoining a residual preserves common
    eigenvalues. Iterating this fact proves the first equality. Since
    $\mathcal T(W)\subseteq \Trim^\infty(W)$, the middle intersection is certainly contained in the last one.

    For the reverse inclusion, let $E$ be a common eigenvalue of every
    terminal word. We then need to prove that $E$ is in fact an
    eigenvalue of every word in $\Trim^\infty(W)$. Suppose, for a contradiction, there exist some words which do not have $E$ as an eigenvalue. Then we can pick some such $u \in \Trim^\infty(W)$ with minimal possible length. Since $u$ must be nonterminal, we can write it as $u =w_1\ell w_2$ with two properly shorter words. By minimality, however, $w_1$ and $w_2$ both must have $E$ as an eigenvalue, hence \Cref{lem:app_gluing} implies $E$ is also an eigenvalue of $u$, a contradiction.
\end{proof}

\begin{cor}\label{cor:app_trimming_uc}
   Suppose $W_s(w)$ is finite. For a given potential $V$ the word $w$ satisfies unique continuation
    at $s$ if and only if
    \[
        \bigcap_{t\in\mathcal T(W_s(w))}
            \operatorname{spec}H_t(V)=\varnothing.
    \]
\end{cor}
This finishes the proof of \Cref{prop:uc_intro}, since $\varepsilon\in \mathrm{Trim}^\infty(W_s(w))$ implies $\varepsilon$ is the only terminal word.

We can now also give a simple sufficient condition for failure of unique
continuation when exactly two terminal words remain:

\begin{prop}
\label{proposition:app_two_terminal}
    Suppose $u_1, u_2$ are two finite words, $u_1$ is properly shorter than $u_2$, $1\leq|u_1|<|u_2|$, and that some letter $\mathtt{a}$ occurs in the short word $u_1$ but not in the long word $u_2$. 
    
    For any given collection of real numbers $\{v_\ell: \ell \in \mathcal{A}\setminus \{\mathtt{a}\}\}$ there exists a real number $\lambda$ such that the matrices $H_{u_1}(V_\lambda),H_{u_2}(V_\lambda)$ have a shared
    eigenvalue for the potential \[ V_\lambda(\ell)=\begin{cases}
        v_\ell & \text{if }\ell \neq \mathtt{a}\\
        \lambda & \text{if }\ell = \mathtt{a}.
    \end{cases} \]

In particular, if $\mathcal{T}(W_s(w))=\{u_1,u_2\}$ are the only terminal words of some word $w$, then there exists a potential such that $w$ does not satisfy unique continuation at $s$.
\end{prop}
\begin{proof}
Using a unitary transformation $U$ which reorders the $\mathtt{a}$-sites to come first we can bring $H_{u_1}(V_\lambda)$ into the form
\[ U H_{u_1}(V_\lambda) U^{-1}=\begin{pmatrix}
A+ \lambda {\bf 1}& C^*\\
C & D
\end{pmatrix} \]
with matrices $A,C,D$ that do not depend on $\lambda$. By the Schur complement, 
$$ \det(H_{u_1}(V_\lambda)-E{\bf 1})=\det(D-E)\det(A+(\lambda-E)I-C^*(D-E{\bf 1})^{-1}C) $$
any given $E$ is an eigenvalue if $E$ is not an eigenvalue of $D$ and $\lambda$ is an eigenvalue of 
\begin{equation}
\label{eq:schur_equation}
E{\bf 1}-C^*(E{\bf 1}-D)^{-1}C-A.
\end{equation}

The eigenvalues of Dirichlet matrices are always simple, hence $H_{u_2}(V_\lambda)$ has $|u_2|$ distinct eigenvalues and they also do not depend on $\lambda$. Since $D$ has properly less than $|u_2|$ eigenvalues there must exist some eigenvalue $E$ of $H_{u_2}(V_\lambda)$ which is not an eigenvalue of $D$. Picking any such $E$, we can then choose for $\lambda$ any eigenvalue of \eqref{eq:schur_equation} and then $H_{u_1}(V_\lambda)$ and $H_{u_2}(V_\lambda)$ both have $E$ as an eigenvalue.
\end{proof}

Note now that the counterexamples of \cref{sec:construct_counter} are precisely of the form given in the Proposition, hence this already constitutes a proof of \cref{prop:uc_intro}. However, we will also compute the spectra for the return words quite explicitly in the next section as well.

\begin{remark}
It is interesting to note that the form of the difference equation is invariant under reflections and hence one has $\sigma(H_u)=\sigma(H_{R(u)})$ for $R(u)$ the reflection of $u$. Thus, words $\mathtt{ab}$ and $\mathtt{ba}$ have the same eigenvalues for every choice of potential, even though they do not trim to the empty word. To account for this symmetry one may apply the trimming operations to the symmetrized set of words $W\cup R(W)$ instead and note that $\varepsilon\in \Trim^\infty(W\cup R(W))$ is also an obstruction to the existence of a common eigenvalue.

However, even taking reflections into account these trimming operations alone do not account for a complete classification of obstructions to common eigenvalues. For example, two words $\mathtt{ab}$ and $\mathtt{aabb}$ also never have a common eigenvalue, as one can see by computing their characteristic polynomials $p_u(E)=\det(E-H_u)$ which satisfy the non-trivial relation
\[ p_{\mathtt{aabb}}(E)=p_{\mathtt{ab}}(E)^2-p_{\mathtt{ab}}(E)-1-(V(\mathtt{a})-V(\mathtt{b}))^2 \]
and hence the left-hand side is strictly negative if $p_{\mathtt{ab}}(E)$ vanishes. It is not clear whether this relation could be explained as a special case of some significantly more general class of algebraic or combinatorial relations that provide obstructions to common eigenvalues.
\end{remark}

\subsection{Spectral consequences of failure of unique continuation}
In this section we prove the spectral trichotomy of Proposition~\ref{prop:spectral_trichotomy} and show that all three cases can occur. Essentially, if unique continuation fails then the Dirichlet blocks $H_u(V)$ have a common eigenvalue and the non-trivial solution which vanishes at the letter $s$ is obtained as in the proof of Proposition~\ref{prop:app_blocks} by gluing together their respective eigenfunctions up to multiplicative constants. Depending on the relative frequencies of those blocks and on whether the eigenfunctions grow or decay from left to right the solution will then be exponentially growing or decaying at a specific rate.
\begin{proof}(of Proposition~\ref{prop:spectral_trichotomy})
Since all phases have the same collection of return words, failure
of unique continuation for any phase implies that $E$ is a common eigenvalue of
their Dirichlet matrices, thus unique continuation fails for every phase. For every return word $u$, let $\varphi_u$
be an eigenvector with energy $E$ and define the endpoint ratio
$$
r(u)=\frac{\varphi_u(|u|)}{\varphi_u(1)}.
$$
Both numerator and denominator are nonzero since a Dirichlet solution cannot vanish on two consecutive sites.

Fix some $x\in G$ and normalize the non-trivial solution vanishing at $s$
to satisfy $\phi(0)=0$ and $\phi(1)=1$. We write $w=w(x)$ in terms
of return words:
$$
w\rvert_{\Z_{\geq0}}=s u_1 s u_2 s\cdots
$$
and label by $n_0=0$ and
then $n_1,n_2,\ldots$ the consecutive occurrences of $s$. One has
$$
\phi(n_{j+1}+1)=-r(u_{j+1})\phi(n_j+1)
$$
for every $j\geq0$, since the difference equation at $n_{j+1}$ gives
$$\phi(n_{j+1}+1)=-\phi(n_{j+1}-1),$$ and between $n_j$ and $n_{j+1}$
the solution $\phi$ coincides with $\varphi_{u_{j+1}}$ up to a factor.
Iterating this, one can read off the asymptotic growth rate of this
solution from
$$
\frac{1}{n_m}\log|\phi(n_m+1)|
=
\frac{1}{n_m}\sum_{i=1}^{m}\log|r(u_i)|.
$$

It is easy to express this as an average
over the return words weighted by their frequencies. Let $u(y)$
for $y\in G$ be the return word starting at phase $y$. Then we can
write this more properly as an average over an irrational rotation
$$
\frac{1}{n_m}\log|\phi(n_m+1)|
=
\frac{1}{n_m}\sum_{i=0}^{n_m-1}g(x+i\alpha),
$$
with the function
$$
g(y)=
\begin{cases}
\log|r(u(y))|,&\text{if }y\in G,\\
0,&\text{if }y\notin G.
\end{cases}
$$
Since $g$ is piecewise constant, unique ergodicity implies that the averages converge uniformly to
$$
\Gamma=\int_G g(y)\,dy = \sum_{u\in W_s(w)}|G_u|\,\log|r(u)|\,,
$$
where $\T\sim[0,1)$ is normalized to have measure $1$ and where $|G_u|$ is the Lebesgue measure of the set
$G_u=\{y\in G:u(y)=u\}$.

For any solution $\psi$ at energy $E$, set
$\Phi(n)=(\psi(n+1),\psi(n))^{\mathsf T}$. Then
$$
    \Phi(n)=A_E(T^n x)\Phi_\psi(n-1),\qquad
    A_E(y)=\begin{pmatrix}E-V(\L(y))&-1\\1&0\end{pmatrix}.
$$
Since the return times are uniformly bounded and
the matrices $A_E(y)$ and their inverses are bounded, the norms of any
$\Phi(n)$ and $\Phi(n_m)$ for $n_m$ closest to $n$ differ by at most a uniformly bounded factor.
The latter norm is $|\phi(n_m+1)|$, so
\[
    \lim_{n\to+\infty}\frac{1}{n}\log\|\Phi(n)\|=\Gamma,
    \qquad
    \lim_{n\to-\infty}\frac{1}{|n|}\log\|\Phi(n)\|=-\Gamma.
\]
On each half-line the Dirichlet condition at $0$ determines the solution
up to a scalar multiple. Thus (i) holds precisely when $\Gamma<0$ and
(ii) precisely when $\Gamma>0$.

Let $L(E)$ be the top Lyapunov exponent of the cocycle $(T,A_E)$
with respect to Lebesgue measure. By Oseledets' theorem, for almost every $x\in\T$ and every non-trivial solution $\psi$, one must have
$$
\lim_{n\to+\infty}\frac{1}{n}\log\|\Phi(n)\|
\in\{-L(E),L(E)\}.
$$
Since $G$ has positive measure, it follows that
$$
    L(E)=|\Gamma|.
$$
In particular, (iii) can hold only if $\Gamma=0$.

Suppose now that $\Gamma=0$, then $\phi$ grows subexponentially in both directions. 
For every continued-fraction denominator $q$ of $\alpha$, the
Denjoy-Koksma inequality gives the deterministic bound
$$
\left|
q\Gamma-\sum_{i=0}^{q-1}g(x+i\alpha)
\right|
\leq\mathrm{Var}(g).
$$
For each such $q$, let $n(q)$ be the smallest $n_j$ with $n_j\geq q$ and $n(-q)$ be the largest $n_j$ with $n_j \leq -q$.
Since there are no visits to $G$ during $[q,n(q))$, one has
$$
\log|\phi(n(q)+1)|
=
\sum_{i=0}^{n(q)-1}g(x+i\alpha)
=
\sum_{i=0}^{q-1}g(x+i\alpha).
$$
Thus $\Gamma=0$ implies
$$
e^{-\mathrm{Var}(g)}
\leq|\phi(n(q)+1)|
\leq e^{\mathrm{Var}(g)}
$$
for every such $q$. Letting $q$ and thus $n(q)$ tend to $+\infty$ we can thus see that $\phi$ does not tend
to $0$ at $+\infty$. Mirroring the argument shows that $\phi$ does not tend to $0$ at $-\infty$ either. We conclude that $\phi$ is not $\ell^2$-normalizable and therefore not an eigenfunction. However, the truncations $\phi_q$ of $\phi$ to $[n(-q),n(q)]$ give a Weyl sequence $\phi_q/\|\phi_q\|$, since $$\|(H_{w(x)}(V)-E)\phi_q\|^2=|\phi(n(-q)-1)|^2+|\phi(n(q)+1)|^2 \leq 2 e^{2\mathrm{Var}(g)}$$ is bounded but $\|\phi_q\|\to \infty$ with $q\to \infty$. By Weyl's criterion we have $E\in \mathrm{spec}_{\mathrm{ess}}(H_{w(x)}(V))$ as we wanted to show.

Finally, since every orbit intersects $G$ we can in case (iii) drop the restriction from $x\in G$ to any $x\in \T$.
\end{proof}

As an example we revisit the counterexamples from \cref{sec:construct_counter}. 

\begin{lem}
For every irrational $\alpha$, the partition of
Proposition~\ref{prop:counterexample_construction} fails unique
continuation for some $V$ and $E$. Moreover, each of the alternatives
(i), (ii), (iii) of Proposition~\ref{prop:spectral_trichotomy} occurs for some
choice of $V$ and $E$.
\end{lem}
\begin{proof}
By symmetry under reflections it is enough to consider $0<\alpha<1/2$ and set $q=\lfloor1/\alpha\rfloor$. For the given partition we have exactly the two return words $u=\mathtt{a}^{q-2}\mathtt{b}$ and $v=\mathtt{a}^{q-1}\mathtt{c}$. 
We set $V(\mathtt{a})=0$ without loss of generality since shifting $V$ by a constant just modifies $E$. Therefore, the eigenvalue equation is almost the same as that of the free Dirichlet problem with only a modification at the final site. It is therefore easy to solve for the spectrum using transfer matrices: 
Let $P_k(E)=\det(\Delta_k-E{\bf 1}_k)$, where $\Delta_k$
is the free Dirichlet Laplacian on $k$ sites, with the
conventions $P_0(E)=1$ and $P_{-1}(E)=0$.
By the recurrence relation
$$
P_{k+1}(E)=-EP_k(E)-P_{k-1}(E),
$$
the free Dirichlet solution satisfies, for every $n\geq0$,
$$
\begin{pmatrix}
\phi(n+1)\\
\phi(n)
\end{pmatrix}
=(-1)^n
\begin{pmatrix}
P_n(E)\\
-P_{n-1}(E)
\end{pmatrix}\phi(1).
$$
For a word of the form $\mathtt{a}^n\mathtt{b}$ this is followed up with one more one-step transfer matrix and therefore a non-trivial solution with Dirichlet boundary
conditions must satisfy
$$
\begin{pmatrix}
0\\
\phi(n+1)
\end{pmatrix}
=
(-1)^n \begin{pmatrix}
E-V(\mathtt{b}) & -1\\
1 & 0
\end{pmatrix}
\begin{pmatrix}
P_n(E)\\
-P_{n-1}(E)
\end{pmatrix}\phi(1).
$$
The first entry gives the equation
$$
0=(E-V(\mathtt{b}))P_n(E)+P_{n-1}(E)
$$
which determines existence of a non-trivial solution, and by the second equation the corresponding eigenvector then satisfies
\begin{equation}
\label{eq:endpoint_ratio}
|\phi(n+1)|=|P_n(E)|\,|\phi(1)|.
\end{equation}
In the example we have two return words $u=\mathtt{a}^{q-2}\mathtt{b}$ and $v=\mathtt{a}^{q-1}\mathtt{c}$ and get a common eigenvalue $E$ if
$$
V(\mathtt{b})=E+\frac{P_{q-3}(E)}{P_{q-2}(E)}
$$
and
$$
V(\mathtt{c})=E+\frac{P_{q-2}(E)}{P_{q-1}(E)},
$$
provided neither $P_{q-2}(E)$ nor $P_{q-1}(E)$ vanishes. 
For any given energy $E$ we thus found $V(\mathtt{b})$ and $V(\mathtt{c})$ which make $E$ a common eigenvalue. Moreover, the endpoint ratio \eqref{eq:endpoint_ratio} does not depend explicitly on $V(\mathtt{b})$ nor $V(\mathtt{c})$, giving the growth rate
$$\Gamma= |G_{u}|\log|P_{q-2}(E)| + |G_{v}| \log |P_{q-1}(E)|.$$
The right-hand side approaches $-\infty$ at any zero of either polynomial and approaches $+\infty$ for large $|E|$, thus it is easy to see every growth rate $\Gamma\in \R$ can be achieved for some $E$ and then choosing the potential values $V(\mathtt{b})$ and $V(\mathtt{c})$ as above.
\end{proof}
\begin{remark}
Since all interval endpoints are on the same $T$-orbit, the Schrödinger operator is associated to a quasi-Sturmian subshift. By a result of Damanik and Lenz \cite{DL03} the full-line operators on $\ell^2(\Z)$ therefore have for every phase $x$ purely singular continuous spectrum and therefore no eigenvectors. As we saw here, the half-line Schrödinger operators may have additional eigenvalues even on sets of phases of positive measure.
\end{remark}

\begin{remark}
With an eye on the applications to monotone potentials it is interesting to check if there are also monotone counterexamples, i.e. ones satisfying $V(\mathtt{a})\leq V(\mathtt{b})\leq V(\mathtt{c})$ if $\mathtt{a},\mathtt{b},\mathtt{c}$ are the consecutive letters as one goes around the circle clockwise. It is easy to see that the answer is yes, since any three real numbers are either increasing or decreasing up to cyclic permutations. After a suitable rotation and possibly also reflection of the intervals, any given four-interval counterexample to unique continuation therefore becomes monotone. 

Theorem 4.2 of \cite{JLS26} proves that for piecewise differentiable monotone sampling functions the corresponding quasi-periodic Schrödinger operators have anti-Lipschitz eigenvalue curves if their jump discontinuities are not on the same orbit and at least some interval has positive derivative. On the other hand, any sampling function which takes arbitrary values on $G$ and is piecewise constant on the intervals corresponding to the letters $\mathtt{a}$, $\mathtt{b}$, $\mathtt{c}$ fails to have the anti-Lipschitz property whenever the return words have a common eigenvalue. As there exist monotone counterexamples, we conclude the condition on the location of the jumps cannot be dropped entirely.
\end{remark}

{\small {\bf Acknowledgements.}
This work began during the 2026 Marco Troper Summer Scholars
Program at the University of California, Berkeley. We are grateful to the Troper-Wojcicki family for their generous support of the program as well as Svetlana Jitomirskaya and the rest of the organizational team for making it possible. We also thank our fellow mentors and participants for the many stimulating discussions and the welcoming atmosphere throughout the summer.}
    \vspace{0.2cm}

{\small {\bf Use of AI Tools.}
    AI tools were used to write code for return word simulations, to check proofs for errors, and to improve the exposition and layout of the paper. No AI tools were used in developing the mathematical results. }

    \bibliographystyle{amsplain}
    \bibliography{references}

\providecommand{\bysame}{\leavevmode\hbox to3em{\hrulefill}\thinspace}
\providecommand{\MR}{\relax\ifhmode\unskip\space\fi MR }
\providecommand{\MRhref}[2]{%
  \href{http://www.ams.org/mathscinet-getitem?mr=#1}{#2}
}
\providecommand{\href}[2]{#2}
\begin{thebibliography}{10}

\bibitem{AD02}
B.~Adamczewski and D.~Damanik, \emph{Linearly recurrent circle map subshifts and an application to {Schr{\"o}dinger} operators}, Ann. Henri Poincar{\'e} \textbf{3} (2002), 1019--1047.

\bibitem{BBL24}
R.~Band, S.~Beckus, and R.~Loewy, \emph{The dry ten {Martini} problem for {Sturmian} hamiltonians}, 2024, arXiv:2402.16703, revised 2026.

\bibitem{BIST89}
J.~Bellissard, B.~Iochum, E.~Scoppola, and D.~Testard, \emph{Spectral properties of one dimensional quasi-crystals}, Comm. Math. Phys. \textbf{125} (1989), 527--543.

\bibitem{DK05}
D.~Damanik and R.~Killip, \emph{Ergodic potentials with a discontinuous sampling function are non-deterministic}, Math. Res. Lett. \textbf{12} (2005), 187--192.

\bibitem{DKL00}
D.~Damanik, R.~Killip, and D.~Lenz, \emph{Uniform spectral properties of one-dimensional quasicrystals, {III}. {$\alpha$}-continuity}, Comm. Math. Phys. \textbf{212} (2000), 191--204.

\bibitem{DL06}
D.~Damanik and D.~Lenz, \emph{Zero-measure {Cantor} spectrum for {Schr{\"o}dinger} operators with low-complexity potentials}, J. Math. Pures Appl. (9) \textbf{85} (2006), 671--686.

\bibitem{DamanikFillman24}
David Damanik and Jake Fillman, \emph{One-dimensional ergodic {S}chr{\"o}dinger operators. {II}. {S}pecific classes}, Graduate Studies in Mathematics, vol. 249, Amer. Math. Soc., Providence, RI, 2024.

\bibitem{DL03}
David Damanik and Daniel Lenz, \emph{Uniform spectral properties of one-dimensional quasicrystals, {IV}. {Quasi-Sturmian} potentials}, Journal d'Analyse Math\'ematique \textbf{90} (2003), 115--139.

\bibitem{DP86}
F.~Delyon and D.~Petritis, \emph{Absence of localization in a class of {Schr{\"o}dinger} operators with quasiperiodic potential}, Comm. Math. Phys. \textbf{103} (1986), 441--444.

\bibitem{Durand98}
Fabien Durand, \emph{A characterization of substitutive sequences using return words}, Discrete Math. \textbf{179} (1998), no.~1-3, 89--101.

\bibitem{HP26}
L.~Hetzel and R.~Pavlov, \emph{Periodic structure and {Schr{\"o}dinger} operators for codings of circle rotations}, 2026, arXiv:2609.00301.

\bibitem{HoltonZamboni99}
Charles Holton and Luca~Q. Zamboni, \emph{Descendants of primitive substitutions}, Theory Comput. Syst. \textbf{32} (1999), no.~2, 133--157.

\bibitem{JLS26}
Svetlana Jitomirskaya, Netanel Levi, and Tom Stoiber, \emph{(sharp arithmetic) localization beyond transversality}, Preprint, arXiv:2610.17139 [math.SP], 2026.

\bibitem{Kaminaga96}
M.~Kaminaga, \emph{Absence of point spectrum for a class of discrete {Schr{\"o}dinger} operators with quasiperiodic potential}, Forum Math. \textbf{8} (1996), 63--70.

\bibitem{KP19}
Johannes Kellendonk and Emil Prodan, \emph{Bulk--boundary correspondence for {Sturmian} {Kohmoto}-like models}, Annales Henri Poincar{\'e} \textbf{20} (2019), no.~6, 2039--2070.

\bibitem{KS25}
Johannes Kellendonk and Lorenzo Scaglione, \emph{Augmentation and bulk edge correspondence for one dimensional aperiodic tight binding operators}, 2025.

\bibitem{KKT83}
M.~Kohmoto, L.~P. Kadanoff, and C.~Tang, \emph{Localization problem in one dimension: Mapping and escape}, Phys. Rev. Lett. \textbf{50} (1983), 1870--1872.

\bibitem{Kotani89}
S.~Kotani, \emph{{Jacobi} matrices with random potentials taking finitely many values}, Rev. Math. Phys. \textbf{1} (1989), 129--133.

\bibitem{Lothaire02}
M.~Lothaire, \emph{Algebraic combinatorics on words}, Encyclopedia Math. Appl., vol.~90, Cambridge University Press, Cambridge, 2002.

\bibitem{MasakovaPelantova13}
Zuzana Mas{\'a}kov{\'a} and Edita Pelantov{\'a}, \emph{Itineraries induced by exchange of two intervals}, Acta Polytechnica \textbf{53} (2013), no.~5, 444--449.

\bibitem{OPRSS83}
S.~{\"O}stlund, R.~Pandit, D.~Rand, H.~J. Schellnhuber, and E.~D. Siggia, \emph{One-dimensional {Schr{\"o}dinger} equation with an almost periodic potential}, Phys. Rev. Lett. \textbf{50} (1983), 1873--1876.

\bibitem{Fogg02}
N.~Pytheas~Fogg, \emph{Substitutions in dynamics, arithmetics and combinatorics}, Lecture Notes in Math., vol. 1794, Springer, Berlin, 2002.

\bibitem{Slater50}
N.~B. Slater, \emph{The distribution of the integers {$N$} for which {$\{\theta N\} < \phi$}}, Proc. Cambridge Philos. Soc. \textbf{46} (1950), 525--534.

\bibitem{Vuillon01}
Laurent Vuillon, \emph{A characterization of {S}turmian words by return words}, European J. Combin. \textbf{22} (2001), 263--275.

\bibitem{Vuillon07}
\bysame, \emph{On the number of return words in infinite words constructed by interval exchange transformations}, Pure Math. Appl. (PU.M.A.) \textbf{18} (2007), no.~3-4, 345--355.

\end{thebibliography}
    
\end{document}